\documentclass[10pt, reqno]{amsart}
\usepackage[a4paper, margin=27mm]{geometry}
\usepackage{amsmath}
\usepackage{amssymb}
\usepackage{amsthm}
\usepackage{mathrsfs}
\usepackage{url}
\newtheorem{dfn}{Definition}[section]
\newtheorem{thm}[dfn]{Theorem}
\newtheorem{prop}[dfn]{Proposition}
\newtheorem{lem}[dfn]{Lemma}
\newtheorem{rem}[dfn]{Remark}
\newtheorem{cor}[dfn]{Corollary}
\newtheorem{exm}[dfn]{Example}
\newtheorem{cnvt}[dfn]{Convention}
\usepackage{color}
\usepackage[bookmarks=false,draft=false,breaklinks,colorlinks]{hyperref}

\begin{document}

\title{NC Integral Representation for Multivariate Operator Means}
\author{Yutaro Nakagawa}
\address{
Graduate School of Mathematics, Nagoya University, 
Furocho, Chikusaku, Nagoya, 464-8602, Japan
}
\email{yutaro-nakagawa@ymail.ne.jp}

\maketitle


\begin{abstract}
Fix an integer $d \geq 2$. 
We study graded functions of $d$ bounded invertible positive operators on separable Hilbert spaces that respect direct sums 
and satisfy monotonicity, congruence invariance, continuity from above and normalization.  
We establish an affine bijection between the class of such functions and the state space of the universal $C^{\ast}$-algebra of the operator system $\mathbb{C}^{d}$.  
Using noncommutative Choquet theory due to Davidson and Kennedy \cite{Dav25, DK25}, we obtain a noncommutative integral representation for every such function. 
The integrand takes the form of a weighted harmonic mean with operator-valued weights. 
In the case $d=2$, the weights reduce to scalars and we recover the Kubo-Ando integral representation of operator means for bounded invertible positive operators. 
As an application of our integral representation, we characterize the noncommutative probability measures representing the Karcher mean. 
\end{abstract}


\section{Introduction}

Kubo and Ando \cite{And80} established a theory of means of two bounded positive operators on a Hilbert space. 
A central result of their theory is an integral representation of these means in terms of parallel sums \cite[Theorem 3.4]{And80}.  
Equivalently, every Kubo-Ando mean can be written as an integral of weighted harmonic means with respect to a probability measure on the unit interval $[0, 1]$. 

A reason why their theory is particularly tractable is that each Kubo--Ando mean is determined by a function of single variable. 
Indeed, if $M$ is a symmetric homogeneous mean of two positive numbers (see \cite[Definition 3.1]{Hia03}), then $M(a, b)=aM(1, b/a)$. 
In the operator setting, $A^{-1/2}BA^{-1/2}$ plays the role of $b/a$. 
More precisely, if $f$ is the operator monotone function given by an operator mean $\sigma$ with $f(t)I=I \sigma (tI)$, then
\[
A \sigma B=A^{1/2}f\left(A^{-1/2}BA^{-1/2}\right)A^{1/2}
\]
for any bounded invertible positive operators $A, B$ on a Hilbert space \cite[(3.8)]{And80}. 
This formula holds even when $A$ and $B$ do not commute. 

The Kubo--Ando integral representation theorem also has a natural interpretation in convex analysis. 
The extreme points of the convex set of Kubo-Ando means are precisely the weighted harmonic means.  
This observation is widely known among specialists in operator means, 
and it essentially dates back to Hansen and Pedersen's work on L\"{o}wner's theorem \cite{Han82}.  
Hence, it is natural to ask whether or not operator means of three or more variables admit integral representations in terms of weighted harmonic means. 
However, the following example shows that scalar weights need not be enough even for a mean of three positive numbers. 

\begin{exm}\label{exminintro}
Let $!$ denote the harmonic mean of two positive numbers and $\Delta_{2}$ denote the set $\{(w_{1}, w_{2}, w_{3}) \in [0, \infty)^{3} : w_{1}+w_{2}+w_{3}=1\}$. 
We define a mean $M$ of three positive numbers by 
\[
M : (0, \infty)^{3} \to (0, \infty), \ M(a, b, c)=\left(\frac{a+b}{2}\right) \, ! \, c. 
\] 
Suppose that there exists a Borel probability measure $\mu$ on $\Delta_{2}$ such that 
\begin{equation}\label{intexpscalar}
M(a, b, c)=\iiint_{\Delta_{2}} \left(w_{1}a^{-1}+w_{2}b^{-1}+w_{3}c^{-1}\right)^{-1} \, d\mu(w_{1}, w_{2}, w_{3})
\end{equation}
for all $(a, b, c) \in (0, \infty)^{3}$. 
Let 
\[
M(0, 1, 1):=\lim_{a \searrow 0} M(a, 1, 1), \quad M(1, 0, 1):=\lim_{b \searrow 0}M(1, b, 1), \quad M(0, 0, 1):=\lim_{a, b \searrow 0}M(a, b, 1). 
\]
Moreover, let $E_{1}:=\{(w_{1}, w_{2}, w_{3}) \in \Delta_{2} : w_{1}=0\}$ and $E_{2}:=\{(w_{1}, w_{2}, w_{3}) \in \Delta_{2} : w_{2}=0\}$. 
We obtain 
\[
M(0, 1, 1)=\mu(E_{1}), \quad M(1, 0, 1)=\mu(E_{2}), \quad M(0, 0, 1)=\mu(E_{1} \cap E_{2}) 
\]
by taking limits in $\eqref{intexpscalar}$. 
The inclusion-exclusion principle gives 
\begin{align*}
M(0, 1, 1)+M(1, 0, 1)-M(0, 0, 1)
&=\mu(E_{1})+\mu(E_{2})-\mu(E_{1} \cap E_{2}) \\
&=\mu(E_{1} \cup E_{2}) \leq 1. 
\end{align*}
Equivalently, $M(0, 1, 1)+M(1, 0, 1) \leq 1+M(0, 0, 1)$. 
On the other hand, by the definition of $M$, 
\[
M(0, 1, 1)=\lim_{a \searrow 0} \left(\frac{a+1}{2}\right) \, ! \, 1=\frac{2}{3}, \quad 
M(1, 0, 1)=\lim_{b \searrow 0} \left(\frac{1+b}{2}\right) \, ! \, 1=\frac{2}{3}, \quad 
M(0, 0, 1)=0. 
\]
Then we obtain $4/3=M(0, 1, 1)+M(1, 0, 1) \leq 1+M(0, 0, 1)=1$, a contradiction. 
However, $M(a, b, c)$ is the $(1, 1)$-entry of the matrix $\left(a^{-1}W_{1}+b^{-1}W_{2}+c^{-1}W_{3}\right)^{-1}$, where 
\[
W_{1}=\begin{bmatrix} 1/4 & \sqrt{2}/4 \\ \sqrt{2}/4 & 1/2 \end{bmatrix}, \quad 
W_{2}=\begin{bmatrix} 1/4 & -\sqrt{2}/4 \\ -\sqrt{2}/4 & 1/2 \end{bmatrix}, \quad 
W_{3}=\begin{bmatrix} 1/2 & 0 \\ 0 & 0 \end{bmatrix}. 
\]
The matrices $W_{1}, W_{2}, W_{3}$ are positive and satisfy $W_{1}+W_{2}+W_{3}=I_{2}$. 
Thus, $M$ admits no integral representation of the form $\eqref{intexpscalar}$ with scalar weights, 
yet it can be recovered from a single weighted harmonic mean with $2 \times 2$ matrix weights. 
\end{exm}

Example $\ref{exminintro}$ shows that 
even a scalar mean of three variables may require operator-valued weights in such a representation. 
Here, taking the $(1, 1)$-entry amounts to compressing a $2 \times 2$ matrix to a one-dimensional subspace. 
This suggests studying matrices of all sizes simultaneously. 
Noncommutative convex analysis \cite{Dav25} (also see \cite{DK25}) provides a natural framework for our purpose.  
For earlier applications of noncommutative function theory to operator means, see e.g., \cite{Han14}, \cite{Pal20}, and \cite{Pal22}. 

Let us take a closer look at the weights in the Kubo--Ando integral representation from the perspective of Gelfand duality. 
Let $\sigma$ be a Kubo--Ando operator mean and let $\nu$ be the probability measure on $[0, 1]$ associated with the operator mean $\sigma$. 
Consider the $C^{\ast}$-algebra $C([0,1])$ of continuous functions on the closed unit interval $[0, 1]$. 
We define $\omega_{1}, \omega_{2} \in C([0,1])$ by $\omega_{1}(s)=1-s$ and $\omega_{2}(s)=s$, respectively.
These are positive elements satisfying $\omega_{1}+\omega_{2}=1$.
For each $t \in [0, 1]$, let $x_{t} : C([0,1]) \to \mathbb{C}$ denote the evaluation map at $t \in [0, 1]$.
The weights $1-t$ and $t$ in the Kubo--Ando integral representation
\begin{equation}\label{KuboAndointrepn}
A \sigma B=\int_{[0,1]} ((1-t)A^{-1}+tB^{-1})^{-1} \, d\nu(t)
\end{equation}
can be viewed as the images of $\omega_{1}$ and $\omega_{2}$ under $x_{t}$, respectively.
Thus, the representation \eqref{KuboAndointrepn} can be rewritten as
\[
A \sigma B=\int_{[0,1]} (x_{t}(\omega_{1})A^{-1}+x_{t}(\omega_{2})B^{-1})^{-1} \, d\nu(t).
\]
Recall that the irreducible representations of $C([0, 1])$ are the evaluation maps $x_{t}$ for $t \in [0, 1]$.
Thus, the weights in the Kubo--Ando integral representation can be viewed as the images of two fixed positive elements $\omega_{1}$ and $\omega_{2}$ 
whose sum is the constant function $1$ under the one-dimensional irreducible representations of $C([0,1])$.
This interpretation suggests that it is natural to consider the images of positive elements of a $C^{\ast}$-algebra under its irreducible representations as weights 
in extending the Kubo--Ando integral representation to three or more variables. 
From this perspective, the two-variable case is rather special.
Indeed, since $\omega_{1}+\omega_{2}=1$ and $\omega_{2}$ is the coordinate function on $[0, 1]$, 
we have $C^{\ast}(1, \omega_{1}, \omega_{2})=C^{\ast}(1, \omega_{2})=C([0,1])$. 
However, for three or more positive elements, the condition that their sum is the unit does not imply that they commute.
Therefore, it is natural to consider a possibly noncommutative $C^{\ast}$-algebra $\mathcal{A}$ 
generated by $d$ positive elements $\omega_{1}, \cdots, \omega_{d}$ whose sum is the unit, and to use the bounded positive operators $x(\omega_{1}), \cdots, x(\omega_{d})$ as weights, 
where $x$ ranges over the unital $\ast$-representations of $\mathcal{A}$ on Hilbert spaces of suitably bounded dimension (as we will see later).  
Moreover, to handle arbitrary $d$-tuples of bounded positive operators as weights, we require the following universal property of $\mathcal{A}$: 
For every unital $C^{\ast}$-algebra $\mathcal{B}$ and every $d$-tuple of positive elements $(W_{1}, \cdots, W_{d}) \in (\mathcal{B})^{d}$ with $\sum_{i=1}^{d}W_{i}=1_{\mathcal{B}}$, 
the correspondence $\omega_{i} \mapsto W_{i}$ extends to a unital $\ast$-homomorphism $\mathcal{A} \to \mathcal{B}$. 
As we will review in Subsection 3.2, such a $C^{\ast}$-algebra can be constructed from the operator system $\mathbb{C}^{d}$ and is called the maximal $C^{\ast}$-algebra of $\mathbb{C}^{d}$. 
This $C^{\ast}$-algebra was originally studied by Kirchberg and Wassermann \cite{KW98}, and is also known as the universal $C^{\ast}$-algebra of $\mathbb{C}^{d}$. 

Fix an integer $d \geq 2$. 
For each cardinal $1 \leq n \leq \aleph_{0}$, fix a Hilbert space $\mathcal{H}_{n}$ of dimension $n$, and let $\mathcal{P}_{n}$ denote the set of bounded invertible positive operators on $\mathcal{H}_{n}$.  
In this paper, we consider graded functions from $\coprod_{1 \leq n \leq \aleph_{0}}(\mathcal{P}_{n})^{d}$ to $\coprod_{1 \leq n \leq \aleph_{0}}\mathcal{P}_{n}$ 
that respect direct sums and satisfy monotonicity, congruence invariance, continuity from above, and normalization. 
It seems natural to impose these conditions on the functions, since both Kubo--Ando means and the Karcher mean \cite{Bha06, Moa05} satisfy them.   
In particular, preservation of direct sums is essential for treating functions in the framework of noncommutative convex analysis. 

Our main result (Theorem $\ref{mainthm}$) gives a noncommutative integral representation for every such function. 
The integrand is given by a weighted harmonic mean with operator-valued weights. 
In Section 6, we will show that Kubo--Ando's representation for bounded invertible positive operators is indeed a special case of our main theorem. 
In Section 7, we will use our result to characterize the noncommutative measures associated with the Karcher mean. 
 

\section{Notation}

Throughout this paper, we fix a positive integer $d \geq 2$. 

Let $\mathbb{N}$ denote the set of all strictly positive integers and let $\aleph_{0}$ denote the cardinal number of $\mathbb{N}$. 
For each cardinal $1 \leq n \leq \aleph_{0}$, fix a Hilbert space $\mathcal{H}_{n}$ of dimension $n$. 
We write $\langle \xi, \eta \rangle_{\mathcal{H}_{n}}$ for the inner product of vectors $\xi, \eta \in \mathcal{H}_{n}$ and 
$\|\xi\|_{\mathcal{H}_{n}}$ for the induced norm $\sqrt{\langle \xi, \xi \rangle_{\mathcal{H}_{n}}}$. 
Inner products are linear in the first variable. 
We write 
$B(\mathcal{H}_{n})$ for the set of all bounded operators on $\mathcal{H}_{n}$, 
$B(\mathcal{H}_{n})_{\rm sa}$ for the set of all bounded self-adjoint operators on $\mathcal{H}_{n}$, 
$B(\mathcal{H}_{n})_{+}$ for the set of all bounded positive operators on $\mathcal{H}_{n}$, 
and $\mathcal{P}_{n}$ for the set of all bounded invertible positive operators on $\mathcal{H}_{n}$. 
Unless otherwise stated, we write $\|T\|$ for the operator norm of a matrix or bounded operator $T$. 

For each $m \in \mathbb{N}$, let $M_{m}(\mathbb{C})$ denote the set of all complex $m \times m$ matrices. 
Also, let $M_{m}(\mathbb{C})_{\rm sa}$ denote the set of all self-adjoint $m \times m$ matrices. 
We write $M_{m}(\mathbb{C})_{+}$ and $M_{m}(\mathbb{C})_{++}$ for the sets of positive semidefinite 
and positive definite matrices in $M_{m}(\mathbb{C})$, respectively. 

We write $I_{n}$ for the identity operator on $\mathcal{H}_{n}$ or the $n \times n$ identity matrix with $n$ finite.  
For a unital $C^{\ast}$-algebra $\mathcal{A}$, let $1_{\mathcal{A}}$ denote its unit. 
For any set $X$, let ${\rm id}_{X}$ denote the identity map on $X$. 

\begin{cnvt}
Throughout this paper, the term ``operator'' refers to a bounded linear operators between Hilbert spaces. 
\end{cnvt}

Let us denote by $\mathcal{P}^{d}$ the set  
\[
\coprod_{1 \leq n \leq \aleph_{0}} (\mathcal{P}_{n})^{d} \ \left(\subset \coprod_{1 \leq n \leq \aleph_{0}} (B(\mathcal{H}_{n})_{+})^{d} \right). 
\]
Similarly, let us denote by $\mathcal{P}$ the set  
\[
\coprod_{1 \leq n \leq \aleph_{0}} \mathcal{P}_{n} \ \left(\subset \coprod_{1 \leq n \leq \aleph_{0}} B(\mathcal{H}_{n})_{+} \right). 
\]

A function
\[
M : \mathcal{P}^{d} \to P
\]
is graded if $M\left((\mathcal{P}_{n})^{d}\right) \subset \mathcal{P}_{n}$ for every $1 \leq n \leq \aleph_{0}$.
Let $\mathfrak{M}_{d}$ denote the set of all graded functions satisfying the following conditions at each level. 
\begin{quote}
\begin{enumerate}
  \item[(M1)] If $A_{i}, B_{i} \in \mathcal{P}_{n}$ and $A_{i} \leq B_{i}$ for all $i=1, \cdots, d$, then 
  \[
  M(A_{1}, \cdots, A_{d}) \leq M(B_{1}, \cdots, B_{d}).
  \] 
  \item[(M2)] For every $(A_{1}, \cdots, A_{d}) \in (\mathcal{P}_{n})^{d}$ and every invertible $S \in B(\mathcal{H}_{n})$, 
  \[
  M(S^{\ast}A_{1}S, \cdots, S^{\ast}A_{d}S)=S^{\ast}M(A_{1}, \cdots, A_{d})S.
  \]   
  \item[(M3)] If $A_{i}, A_{i}^{(k)} \in \mathcal{P}_{n}$ for all $i=1, \cdots, d$ and $k \in \mathbb{N}$, and $A_{i}^{(k)} \searrow A_{i}$ 
  in the strong operator topology as $k \to \infty$ for each $i=1, \cdots, d$, 
  then 
  \[
  M(A_{1}^{(k)}, \cdots, A_{d}^{(k)}) \to M(A_{1}, \cdots, A_{d})
  \]
  in the strong operator topology as $k \to \infty$.  
  \item[(M4)] $M(I_{n}, \cdots, I_{n})=I_{n}$. 
  \item[(M5)] If $\{(A_{1}^{(i)}, \cdots, A_{d}^{(i)}) \in (P_{n_{i}})^{d} : i \in I\}$ is a finite or countably infinite family such that 
  \[
  \left(\bigoplus_{i \in I}A_{1}^{(i)}, \cdots, \bigoplus_{i \in I}A_{d}^{(i)}\right) \in \mathcal{P}^{d}, 
  \] 
  then 
  \[
  M\left(\bigoplus_{i \in I}A_{1}^{(i)}, \cdots, \bigoplus_{i \in I}A_{d}^{(i)}\right)=\bigoplus_{i \in I}M\left(A_{1}^{(i)}, \cdots, A_{d}^{(i)}\right). 
  \]
\end{enumerate}
\end{quote}

Our axioms are based on the conditions in \cite{Hia18}. 
Conditions (M1)--(M4) are standard properties of Kubo--Ando means \cite{And80}.  
Although Condition (M5) may appear technical at first, 
both Kubo--Ando means and the Karcher mean \cite{Bha06, Moa05} satisfy it. 
Moreover, preservation of direct sums is an important property of nc functions (Definition $\ref{ncfunctions}$).


\section{Preliminaries}

\subsection{NC convex sets and nc functions}

Let $E$ be an operator space. 
Let $M_{m, n}(E)$ denote the operator space of $m \times n$ matrices over $E$ with uniformly bounded finite submatrices.  
We write $M_{n}(E)$ for $M_{n, n}(E)$. 
When $E=\mathbb{C}$, we simply write $M_{m, n}$ and $M_{n}$. 
In nc convex analysis, $m$ and $n$ may be infinite cardinals even when $E=\mathbb{C}$. 
For the infinite-dimensional case, we refer the reader to \cite[Example 14.14.13]{Dav25} or \cite[Section 2.1]{DK25}. 
We fix a Hilbert space $\mathcal{H}_{n}$ of dimension $n$ for each cardinal $n$. 
Note that $M_{m, n}(E)$ is an $M_{m}$-$M_{n}$ bimodule. 

We fix a sufficiently large infinite cardinal number $\kappa_{0}$ (see \cite[Section 16.4]{Dav25} or \cite[Section 2.1]{DK25}). 
Let $\mathcal{M}(E)$ denote the disjoint union 
\[
\coprod_{1 \leq n \leq \kappa_{0}} M_{n}(E). 
\]
In particular, let $\mathcal{M}$ denote the disjoint union $\coprod_{1 \leq n \leq \kappa_{0}} M_{n}$. 
The fixed cardinal $\kappa_{0}$ plays no role except to make this disjoint union a set. 
For the proof of our main theorem (Theorem \ref{mainthm}), it is enough to take $\kappa_{0}=\aleph_{0}$. 
We use $I_{n}$ for the identity of $M_{n}$. 

If $E$ is a dual operator space, i.e., $E$ has a predual $E_{\ast}$, 
each $M_{n}(E)$ can be identified with the set ${\rm CB}(E_{\ast}, M_{n})$ of all completely bounded maps from $E_{\ast}$ to $M_{n}$. 
In the discussion below, we mainly consider this case since we need the weak$^{\ast}$ topology on $M_{n}(E)$. 

\begin{dfn}[{\cite[Definition 16.4.1]{Dav25}}, {\cite[Definition 2.2.1]{DK25}}]
A subset $K=\coprod_{1 \leq n \leq \kappa_{0}} K_{n} \subset \mathcal{M}(E)$ is noncommutative convex, or nc convex for short, if 
 \begin{enumerate}
   \item $K_{n} \subset M_{n}(E)$ for all $1 \leq n \leq \kappa_{0}$. 
   \item If $\{x_{i} \in K_{n_{i}} : i \in I\}$ is a bounded set 
   and $\{\alpha_{i} \in M_{n, n_{i}} : i \in I\}$ is a family of isometries with $\sum_{i \in I}\alpha_{i}\alpha_{i}^{\ast}=I_{n}$ in the strong operator topology, 
   then 
   \[
   \sum_{i \in I} \alpha_{i}x_{i}\alpha_{i}^{\ast} \in K_{n}.
   \]
   \item If $\beta \in M_{m, n}$ is an isometry and $x \in K_{m}$, 
   then $\beta^{\ast}x\beta \in K_{n}$.  
 \end{enumerate}
If $E$ is a dual operator space, 
we say that $K$ is closed if every $K_{n}$ is weak$^{\ast}$ closed and $K$ is compact if every $K_{n}$ is weak$^{\ast}$ compact. 
\end{dfn}

Let $K$ be an nc convex set, and let $\{x_{i} \in K_{n_{i}} : i \in I\}$ be a bounded family. For each $i \in I$, let $\beta_{i} \in M_{n_{i}, n}$, and suppose that $\sum_{i \in I}\beta_{i}^{\ast}\beta_{i}=I_{n}$. 
Then
\[
\sum_{i \in I}\beta_{i}^{\ast}x_{i}\beta_{i} 
\]
belongs to $K_{n}$ and is called an {\it nc convex combination} (see \cite[Remark 16.4.3 (1)]{Dav25} or \cite[Definition 2.2.7]{DK25}). 

The following nc convex set plays an important role in this paper: 
For an operator system $S$, we have ${\rm UCP}(S, M_{n}) \subset {\rm CB}(S, M_{n}) \simeq M_{n}(S^{\ast})$, 
where ${\rm UCP}(S, M_{n})$ is the set of all unital completely positive maps from $S$ to $M_{n}$. 

\begin{dfn}[{\cite[Example 16.4.4 (4)]{Dav25}}, {\cite[Example 2.2.6]{DK25}}]\label{ncstatespofopsys}
Let $S$ be an operator system. 
The compact nc convex set 
\[
\coprod_{1 \leq n \leq \kappa_{0}}{\rm UCP}(S, M_{n})
\]
is called the nc state space of $S$. 
A net $\{x_{i}\}_{i \in I}$ in ${\rm UCP}(S, M_{n})$ converges to $x \in {\rm UCP}(S, M_{n})$ if and only if 
the net $\{x_{i}(s)\}_{i \in I}$ in $M_{n}$ converges to $x(s) \in M_{n}$ with respect to the weak$^{\ast}$ topology for every $s \in S$.  
\end{dfn}

The next two classes of functions on nc convex sets are fundamental to nc convex analysis. 

\begin{dfn}[{\cite[Definition 16.6.1]{Dav25}}, {\cite[Definition 2.5.1]{DK25}}]
Let $K$ and $L$ be nc convex sets. 
A function $a : K \to L$ is said to be nc affine if 
 \begin{enumerate}
   \item $a$ is graded, i.e., \, $a(K_{n}) \subset L_{n}$ for all $1 \leq n \leq \kappa_{0}$. 
   \item $a$ respects direct sums, i.e., \, if $\{x_{i} \in K_{n_{i}} : i \in I\}$ is a bounded set 
   and $\{\alpha_{i} \in M_{n, n_{i}} : i \in I\}$ is a family of isometries with $\sum_{i \in I}\alpha_{i}\alpha_{i}^{\ast}=I_{n}$ in the strong operator topology, 
   then 
   \[
   a\left(\sum_{i \in I} \alpha_{i}x_{i}\alpha_{i}^{\ast}\right)=\sum_{i \in I} \alpha_{i}a(x_{i})\alpha_{i}^{\ast}.
   \]
   \item $a$ respects compressions, i.e., \, if $\beta \in M_{m, n}$ is an isometry and $x \in K_{m}$, 
   then $a(\beta^{\ast}x\beta)=\beta^{\ast}a(x)\beta$.  
 \end{enumerate}
We say that $a$ is continuous if $a|_{K_{n}}$ is continuous from the weak$^{\ast}$ topology to the weak$^{\ast}$ topology for all $1 \leq n \leq \kappa_{0}$,
and $a$ is bounded if 
\[
\|a\|:=\sup_{x \in K} \|a(x)\|<\infty, 
\]
where the norm on the right-hand side is the operator norm. 

If $K$ is compact, let $A(K, L)$ denote the set of all continuous nc affine functions from $K$ to $L$. 
We simply write $A(K)$ for $A(K, \mathcal{M})$. 
\end{dfn}

\begin{dfn}[{\cite[Definition 16.8.1]{Dav25}}, {\cite[Definition 4.2.1]{DK25}}]\label{ncfunctions}
Let $K$ be a compact nc convex set. 
A function $f : K \to \mathcal{M}$ is said to be an nc function if 
 \begin{enumerate}
   \item $f$ is graded, i.e., \, $f(K_{n}) \subset M_{n}$ for all $1 \leq n \leq \kappa_{0}$.
   \item $f$ respects direct sums. 
   Namely, if $\{x_{i} \in K_{n_{i}} : i \in I\}$ is a bounded set 
   and $\{\alpha_{i} \in M_{n, n_{i}} : i \in I\}$ is a family of isometries with $\sum_{i \in I}\alpha_{i}\alpha_{i}^{\ast}=I_{n}$ in the strong operator topology, 
   then 
   \[
   f\left(\sum_{i \in I} \alpha_{i}x_{i}\alpha_{i}^{\ast}\right)=\sum_{i \in I} \alpha_{i}f(x_{i})\alpha_{i}^{\ast}.
   \]
   \item $f$ is unitarily equivariant. 
   Namely, if $\beta \in M_{n}$ is unitary and $x \in K_{n}$, 
   then $f(\beta^{\ast}x\beta)=\beta^{\ast}f(x)\beta$.  
 \end{enumerate}
We say that $f$ is bounded if 
\[
\|f\|:=\sup_{x \in K} \|f(x)\|<\infty, 
\]
and let $B(K)$ denote the set of all bounded nc functions on $K$. 
\end{dfn}

It is known that $B(K)$ is a von Neumann algebra (see \cite[Proposition 16.8.3]{Dav25} or \cite[Proposition 4.2.4]{DK25}) 
and $A(K)$ is an operator system in $B(K)$ (see \cite[Theorem 16.6.4]{Dav25} or \cite[Section 3.2]{DK25}). 
Moreover, we write $C(K)$ for $C^{\ast}(A(K))$, the $C^{\ast}$-subalgebra generated by $A(K)$ in $B(K)$.  

The following analogue of Gelfand duality identifies each complete operator system 
with the space of continuous nc affine functions on its nc state space: 

\begin{thm}[{\cite[Theorem 16.6.5]{Dav25}}, {\cite[Theorem 3.2.3]{DK25}}]\label{catedual}
Let $S$ be a complete operator system and $K$ be its nc state space. 
For $s \in S$, define 
\[
\hat{s} : K \to \mathcal{M}, \ \hat{s}(x)=x(s)
\]
for all $x \in K$. 
Then, $\hat{s}$ is a continuous nc affine function. 
Moreover, the map $S \to A(K)$ given by $s \mapsto \hat{s}$ is a complete order isomorphism. 
\end{thm}

We need an appropriate notion of extreme points in the current noncommutative framework. 
See \cite[Section 16.7]{Dav25}, \cite[Section 6.1]{DK25} and \cite[Chapter 14]{Dav25} for more details. 

\begin{dfn}[{\cite[Definition 16.7.1]{Dav25}}, {\cite[Definition 6.1.1]{DK25}}]
Let $K$ be an nc convex set and $x \in K_{n}$. 
We say that $x$ is an nc extreme point if, for every finite nc convex combination $x=\sum_{i \in I} \alpha_{i}^{\ast}x_{i}\alpha_{i}$ for 
$x_{i} \in K_{n_{i}}$ and non-zero $\alpha_{i} \in M_{n_{i}, n}$ with $\sum_{i \in I} \alpha_{i}^{\ast}\alpha_{i}=I_{n}$, 
each $\alpha_{i}$ is a positive scalar multiple of some isometry $\beta_{i} \in M_{n_{i}, n}$ such that $\beta_{i}^{\ast}x_{i}\beta_{i}=x$ 
and the range of $\beta_{i}$ reduces $x_{i}$. 
The set of all nc extreme points in $K$ is denoted by
\[
\partial K=\coprod_{1 \leq n \leq \kappa_{0}} (\partial K)_{n}, 
\]
where $(\partial K)_{n}$ is the set of all nc extreme points in the $n$-th level $K_{n}$. 
\end{dfn}


\subsection{The maximal (universal) $C^{\ast}$-algebra of an operator system}  

The {\it maximal} $C^{\ast}${\it-algebra} provides a canonical extension of a unital completely positive map on an operator system to a $\ast$-homomorphism. 
We need this extension to treat operator-valued weights. 

\begin{dfn}[{\cite[Definition 16.9.1]{Dav25}}, {\cite[Section 4.5]{DK25}}]\label{maxcstar}
Let $S$ be an operator system. 
  \begin{enumerate}
    \item A $C^{\ast}$-cover of $S$ is a pair $(\mathfrak{A}, \kappa)$ consisting of a unital $C^{\ast}$-algebra $\mathfrak{A}$ 
    and a unital complete isometry $\kappa : S \to \mathfrak{A}$ such that $\mathfrak{A}=C^{\ast}(\kappa(S))$. 
    
    \item A $C^{\ast}$-cover $(\mathfrak{A}, \kappa)$ of $S$ is said to be maximal if, for every $C^{\ast}$-cover $(\mathfrak{B}, j)$ of $S$, 
    there exists a unique surjective $\ast$-homomorphism $\pi : \mathfrak{A} \to \mathfrak{B}$ such that 
    \[
    \pi \circ \kappa=j. 
    \]
    This property is called the universal property. 
    In this case, we call $\mathfrak{A}$ the maximal $C^{\ast}$-algebra of $S$ and denote it by $C^{\ast}_{\rm max}(S)$. 
  \end{enumerate}
\end{dfn}

In this paper, we call $\kappa$ in Definition $\ref{maxcstar}$ (2) {\it the canonical unital completely isometric embedding}. 

The existence of the maximal $C^{\ast}$-algebra of an operator system is not trivial. 
However, we have the following theorem: 

\begin{thm}[{\cite[Theorem 16.9.2]{Dav25}}, {\cite[Section 4.5]{DK25}}]\label{univuniv}
Let $S$ be an operator system. 
Then $C^{\ast}_{\rm max}(S)$ exists. 
Moreover, a $C^{\ast}$-cover $(\mathfrak{A}, \kappa)$ of $S$ is maximal if and only if, 
for every unital $C^{\ast}$-algebra $\mathfrak{B}$ and every unital completely positive map $\varphi : S \to \mathfrak{B}$, 
there exists a unique unital $\ast$-homomorphism $\pi_{\varphi} : \mathfrak{A} \to \mathfrak{B}$ such that $\pi_{\varphi} \circ \kappa=\varphi$. 
\end{thm}

The maximal $C^{\ast}$-algebra $C^{\ast}_{\rm max}(S)$ of an operator system $S$ 
is also known as the {\it universal $C^{\ast}$-algebra} of $S$ in the terminology of Kirchberg and Wassermann \cite{KW98}. 
Following them, we henceforth denote this $C^{\ast}$-algebra by $C_{u}^{\ast}(S)$. 

We equip $\mathbb{C}^{d}$ with the operator system structure given by entrywise complex conjugation, the order unit $[1, \cdots, 1]$ and
the matrix order structure 
\[
M_{n}(\mathbb{C}^{d})_{+}:=(M_{n}(\mathbb{C})_{+})^{d}
\]
under the canonical identification $M_{n}(\mathbb{C}^{d}) \simeq M_{n}(\mathbb{C})^{d}$ for each $n \in \mathbb{N}$. 
Let $e_{1}, \ldots, e_{d}$ denote the standard basis of $\mathbb{C}^{d}$.
Fix a Hilbert space $\mathcal{K}$ and 
a $d$-tuple $W=(W_{1}, \cdots, W_{d}) \in (B(\mathcal{K})_{+})^{d}$ such that $\sum_{i=1}^{d} W_{i}=I_{\mathcal{K}}$. 
We define a linear map $j_{W} : \mathbb{C}^{d} \to B(\mathcal{K})$ by $j_{W}([\lambda_{1}, \cdots, \lambda_{d}])=\sum_{i=1}^{d}\lambda_{i}W_{i}$. 
The map $j_{W}$ is clearly a unital completely positive map since $\mathbb{C}^{d}$ with the operator system structure above is completely order isomorphic to the commutative $C^{\ast}$-algebra 
of all complex $d \times d$ diagonal matrices. 
Let $\kappa : \mathbb{C}^{d} \to C_{u}^{\ast}(\mathbb{C}^{d})$ denote the canonical unital completely isometric embedding. 
Then, by Theorem $\ref{univuniv}$, there exists a unique unital $\ast$-homomorphism $\pi_{W} : C_{u}^{\ast}(\mathbb{C}^{d}) \to B(\mathcal{K})$ such that 
\[
j_{W}=\pi_{W} \circ \kappa. 
\]
Then we have 
\[
\pi_{W}(\omega_{i})=W_{i}
\]
for each $i=1, \cdots, d$, where 
\[
\omega_{i}:=\kappa(e_{i})
\] 
for each $i=1, \cdots, d$. 
We will use this notation repeatedly in what follows. 


\subsection{NC integration} 

Following \cite[Sections 10.2 and 10.3]{DK25} and \cite{Fuj94}, 
we recall some basic definitions and results on integration against measures taking values in spaces of completely positive maps.   

Let $M$ and $N$ be von Neumann algebras whose preduals $M_{\ast}$ and $N_{\ast}$ are norm-separable, and let $Z$ be a topological space. 
We write ${\rm CP}_{\rm nor}(M, N)$ for the set of all normal completely positive maps from $M$ to $N$ and ${\rm Bor}(Z)$ for the $\sigma$-algebra of Borel subsets of $Z$. 

\begin{dfn}[{\cite[Section 10.2]{DK25}}]
A map $\lambda : {\rm Bor}(Z) \to {\rm CP}_{\rm nor}(M, N)$ is called a ${\rm CP}_{\rm nor}(M, N)$-valued Borel measure on $Z$ 
if it is countably additive, i.e., 
\[
\lambda\left(\bigcup_{k=1}^{\infty} E_{k}\right)
=
\sum_{k=1}^{\infty} \lambda\left(E_{k}\right)
\]
for every sequence $\{E_{k}\}_{k=1}^{\infty}$ of pairwise disjoint Borel subsets of $Z$, 
where the convergence of the series on the right-hand side is understood in the point-weak$^{\ast}$ topology on ${\rm CP}_{\rm nor}(M, N)$.  
\end{dfn}

For simplicity, we fix a separable Hilbert space $\mathcal{H}$ and restrict our attention to the case $M=B(\mathcal{H})$. 
This case is enough for the proof of our main result. 
Note that, in this case, the weak$^{\ast}$ topology restricted to every norm-bounded subset of $B(\mathcal{H})$ is metrizable since $B(\mathcal{H})_{\ast}$ is norm-separable. 
We will frequently use this fact in this paper.  

Let $\nu$ be a positive scalar-valued Borel measure on $Z$, 
and let $\lambda$ be a ${\rm CP}_{\rm nor}(B(\mathcal{H}), N)$-valued Borel measure on $Z$. 
For each $a \in B(\mathcal{H})$ and each $\rho \in N_{\ast}$, the map $\lambda_{a, \rho}$ defined by 
\[
\lambda_{a, \rho} : {\rm Bor}(Z) \to \mathbb{C}, \ \lambda_{a, \rho}(E):=\rho\left(\lambda(E)(a)\right)
\]
is a complex Borel measure on $Z$. 
We say that $\lambda$ is {\it absolutely continuous} with respect to $\nu$ 
if $\lambda_{a, \rho}$ is absolutely continuous (as a scalar-valued measure) with respect to $\nu$ for all $a \in B(\mathcal{H})$ and $\rho \in N_{\ast}$. 

We define measurability for $B(\mathcal{H})$-valued functions on $Z$. 

\begin{dfn}[{\cite[Section 10.2]{DK25}}]\label{measoffunction}
Let $f : Z \to B(\mathcal{H})$ be a function. 
  \begin{enumerate}
    \item $f$ is said to be bounded if  
    \[
    \|f\|_{\infty}:=\sup_{z \in Z}\|f(z)\|_{B(\mathcal{H})}<\infty.
    \]
    
    \item $f : Z \to B(\mathcal{H})$ is said to be measurable if its range $f(Z)$ is separable in the weak$^{\ast}$ topology on $B(\mathcal{H})$ 
    and $f^{-1}(E) \in {\rm Bor}(Z)$ for every weak$^{\ast}$ Borel subset $E \subset B(\mathcal{H})$. 
  \end{enumerate}
Let ${\rm BM}(Z, B(\mathcal{H}))$ denote the set of all bounded measurable functions from $Z$ to $B(\mathcal{H})$. 
$({\rm BM}(Z, B(\mathcal{H})), \|\cdot\|_{\infty})$ is a normed space. 
$($It is, in fact, a Banach space.$)$
\end{dfn}

In fact, the weak$^{\ast}$ separability of $f(Z)$ in Definition $\ref{measoffunction}$ (2) is automatic in the current setting since the separability of $\mathcal{H}$ is assumed. 
Indeed, 
\[
f(Z)=\bigcup_{n=1}^{\infty} \left(f(Z) \cap [B(\mathcal{H})]_{n}\right),
\]
where $[B(\mathcal{H})]_{n}$ denotes the closed ball $\{a \in B(\mathcal{H}) : \|a\|_{B(\mathcal{H})} \leq n\}$ for every $n=1, 2, \cdots$. 
Since $\mathcal{H}$ is separable, each of these balls is compact and metrizable in the weak$^{\ast}$ topology. 

For each $\varphi \in B(\mathcal{H})_{\ast}$, we define a semi-norm on ${\rm BM}(Z, B(\mathcal{H}))$ by 
\[
p_{\varphi}(f):=\sup_{z \in Z}\left|\varphi(f(z))\right| 
\]
for every $f \in {\rm BM}(Z, B(\mathcal{H}))$. 
The family of semi-norms $\{p_{\varphi}\}_{\varphi \in B(\mathcal{H})_{\ast}}$ induces a topology on ${\rm BM}(Z, B(\mathcal{H}))$. 

Fix a norm-bounded subset $S \subset {\rm BM}(Z, B(\mathcal{H}))$. 
Then there exists $R>0$ such that $\sup_{f \in S} \|f\|_{\infty}<R$, and hence 
\[
\bigcup_{f \in S} f(Z) \subset [B(\mathcal{H})]_{R}:=\{a \in B(\mathcal{H}) : \|a\|_{B(\mathcal{H})} \leq R\}. 
\]
Since $\mathcal{H}$ is separable, the weak$^{\ast}$ topology on $B(\mathcal{H})$ restricted to the norm-bounded subset $[B(\mathcal{H})]_{R}$ is metrizable. 
Let $\delta$ be a metric inducing this topology on $[B(\mathcal{H})]_{R}$. 
We define a metric $\Delta$ on $S$ by 
\[
\Delta : S \times S \to [0, \infty), \ \Delta(f, g):=\sup_{z \in Z} \delta(f(z), g(z)).
\]
This supremum is finite since $[B(\mathcal{H})]_{R}$ is compact in the metric $\delta$ by the Banach--Alaoglu theorem. 
The topology on $S$ induced by $\Delta$ is called {\it the weak$^{\ast}$-uniform convergence topology} \cite[Section 10.2]{DK25}. 
By definition, a net $\{f_{\lambda}\}_{\lambda \in \Lambda}$ in a norm-bounded subset $S \subset {\rm BM}(Z, B(\mathcal{H}))$ converges to $f \in S$ if and only if 
\[
\sup_{z \in Z} \delta(f_{\lambda}(z), f(z)) \to 0. 
\]
Note that, on $S$, the weak$^{\ast}$-uniform convergence topology coincides with the topology induced by the family of semi-norms $\{p_{\varphi}\}_{\varphi \in B(\mathcal{H})_{\ast}}$. 

\begin{dfn}[{\cite[Section 10.2]{DK25}}]
A function $f \in {\rm BM}(Z, B(\mathcal{H}))$ is said to be {\it simple} if 
\[
f=\sum_{k=1}^{\infty} \chi_{E_{k}} a_{k}, 
\]
where $\{E_{k}\}_{k=1}^{\infty}$ is a countable family of pairwise disjoint Borel subsets of $Z$ 
and $\{a_{k}\}_{k \in \mathbb{N}}$ is a norm-bounded sequence in $B(\mathcal{H})$.  
We denote by ${\rm BS}(Z, B(\mathcal{H}))$ the set of all bounded simple functions from $Z$ to $B(\mathcal{H})$. 
\end{dfn}

We first define the integral of a simple function in ${\rm BS}(Z, B(\mathcal{H}))$. 

\begin{dfn}[{\cite[Definition 3.2]{Fuj94}}]\label{intforsimfunc}
Let $f=\sum_{k=1}^{\infty} \chi_{E_{k}} a_{k} \in {\rm BS}(Z, B(\mathcal{H}))$ be a simple function with $\sup_{k \in \mathbb{N}} \|a_{k}\|<\infty$ 
and let $\lambda$ be a ${\rm CP}_{\rm nor}(B(\mathcal{H}), N)$-valued Borel measure on $Z$. 
Then, the integral of $f$ with respect to $\lambda$ is defined by 
\[
\int_{Z} f\,d\lambda:=\sum_{k=1}^{\infty} \lambda(E_{k})(a_{k}). 
\]
The series on the right-hand side converges in the weak$^{\ast}$ topology on $N$ $($see \cite[Lemma 3.1]{Fuj94}$)$. 
\end{dfn}

Next we will define an integral of a function in ${\rm BM}(Z, B(\mathcal{H}))$. 
As in classical measure theory, we approximate measurable functions by simple functions. 

\begin{lem}[{\cite[Lemma 3.3]{Fuj94}}]\label{FujimotoLem33} 
${\rm BS}(Z, B(\mathcal{H}))$ is dense in ${\rm BM}(Z, B(\mathcal{H}))$ with respect to the weak$^{\ast}$-uniform convergence topology. 
\end{lem}

Fujimoto \cite{Fuj94} proved the following result under an absolute continuity assumption. 
In the case $M=B(\mathcal{H})$, the operator-theoretic proof is given in Appendix A for the reader's convenience. 

\begin{lem}\cite[Lemma 3.7]{Fuj94}\label{intgCauchy}
Let $\lambda$ be a ${\rm CP}_{\rm nor}(B(\mathcal{H}), N)$-valued Borel measure on $Z$ that is absolutely continuous with respect to a scalar-valued Borel measure $\nu$ on $Z$. 
If a sequence $\{s_{n}\}_{n \in \mathbb{N}}$ in ${\rm BS}(Z, B(\mathcal{H}))$ is a Cauchy sequence in the weak$^{\ast}$-uniform convergence topology, 
then 
\[
\left\{\int_{Z} s_{n} \, d\lambda \right\}_{n \in \mathbb{N}}
\]
is a Cauchy sequence in the weak$^{\ast}$ topology on $N$. 
\end{lem}

By Lemma \ref{FujimotoLem33} and Lemma \ref{intgCauchy},  
the linear map 
\[
{\rm BS}(Z, B(\mathcal{H})) \to N, \ s \mapsto \int_{Z} s \,d\lambda
\]
has a unique linear extension to ${\rm BM}(Z, B(\mathcal{H}))$ 
whose restriction to each norm-bounded subset is continuous from the weak$^{\ast}$-uniform convergence topology to the weak$^{\ast}$ topology on $N$. 
This fact enables us to define an integral for $f$ in ${\rm BM}(Z, B(\mathcal{H}))$. 
We also write 
\[
\int_{Z} f\,d\lambda
\]
for the value of this extension at $f \in {\rm BM}(Z, B(\mathcal{H}))$ and call it the {\it integral} of $f$ with respect to $\lambda$. 
The integral is well defined by the uniqueness of the extension. 


\subsection{NC integral representation theorem}

For the rest of this paper, we take $\kappa_{0}=\aleph_{0}$, 
where $\kappa_{0}$ is an infinite cardinal number that makes the disjoint union $\coprod_{1 \leq n \leq \kappa_{0}}M_{n}(E)$ a set (see Subsection 3.1). 
For each cardinal $1 \leq n \leq \kappa_{0}$, we will use the Hilbert space $\mathcal{H}_{n}$ of dimension $n$ fixed in Section 2. 

To apply Fujimoto's noncommutative integration theory \cite{Fuj94} to the current framework, 
we need an appropriate notion of a measure on $K$. 

\begin{dfn}[{\cite[Definition 10.3.2]{DK25}}]
Let $K$ be a compact nc convex set such that $A(K)$ is separable. 
For $1 \leq n \leq \aleph_{0}$, 
a sequence $\lambda=\{\lambda_{m}\}_{1 \leq m \leq \aleph_{0}}$ of 
${\rm CP}_{\rm nor}(B(\mathcal{H}_{m}), B(\mathcal{H}_{n}))$-valued Borel measures $\lambda_{m}$ on $K_{m}$ 
is called a $B(\mathcal{H}_{n})$-valued finite nc measure on $K$ 
if the series 
\[
\sum_{1 \leq m \leq \aleph_{0}} \lambda_{m}(K_{m})(I_{m}) \in B(\mathcal{H}_{n}) 
\]
is weak$^{\ast}$ convergent. 
Moreover, 
 \begin{enumerate}
   \item For $E \in {\rm Bor}(K)$, we define $\lambda(E)$ by 
   \[
   \lambda(E)(\{a_{m}\}_{1 \leq m \leq \aleph_{0}}):=\sum_{1 \leq m \leq \aleph_{0}}\lambda_{m}(E_{m})(a_{m}) 
   \in B(\mathcal{H}_{n})
   \]
   for any uniformly bounded family $\{a_{m}\}_{1 \leq m \leq \aleph_{0}}$ with $a_{m} \in B(\mathcal{H}_{m})$, 
   where $E_{m}:=E \cap K_{m}$ and the convergence of the series on the right-hand side is understood in the weak$^{\ast}$ topology on $B(\mathcal{H}_{n})$.  
   Note that $E \in {\rm Bor}(K)$ if and only if $E_{m} \in {\rm Bor}(K_{m})$ for all $1 \leq m \leq \aleph_{0}$. 
   
   \item $\lambda$ is said to be supported in the nc extreme points $\partial K$ if 
   \[
   \lambda_{m}\left(K_{m} \backslash (\partial K)_{m}\right)=O_{n, m}
   \]
   for all $1 \leq m \leq \aleph_{0}$, where $O_{n, m}$ is the zero map $B(\mathcal{H}_{m}) \to B(\mathcal{H}_{n})$. 
   Note that by \cite[Lemma 10.3.1]{DK25}, $(\partial K)_{m}$ is a Borel subset of $K_{m}$ for every $1 \leq m \leq \aleph_{0}$. 
   
   \item $\lambda$ is called a $B(\mathcal{H}_{n})$-valued nc probability measure on $K$ if 
   \[
   \sum_{1 \leq m \leq \aleph_{0}} \lambda_{m}(K_{m})(I_{m})=I_{n}, 
   \]
   where the convergence of the series on the left-hand side is understood in the weak$^{\ast}$ topology on $B(\mathcal{H}_{n})$.  
   
   \item $\lambda$ is said to be admissible if each $\lambda_{m}$ is absolutely continuous with respect to some scalar-valued measure on $K_{m}$. 
 \end{enumerate}
\end{dfn}  

Although the integral can be defined for a larger class of nc functions (see \cite[Definition 9.2.1]{DK25}), 
we restrict our attention to $C(K)$,  
which is enough for the proof of our main result. 
See \cite[Section 10.3]{DK25} for more details on the measurability of functions in $C(K)$. 

Let $f \in C(K)_{+}$ and let $\lambda=\{\lambda_{m}\}_{1 \leq m \leq \aleph_{0}}$ be an admissible $B(\mathcal{H}_{n})$-valued finite nc measure on $K$. 
Since $\lambda$ is admissible, the construction following Lemma $\ref{intgCauchy}$ with $Z=K_{m}$ shows that the integral 
\[
\int_{K_{m}} f \, d\lambda_{m} \in B(\mathcal{H}_{n})
\]
is well defined for all $1 \leq m \leq \aleph_{0}$. 
Recall that $C(K)_{+} \subset B(K)$ and $B(K)$ is the set of all bounded nc functions on $K$.  
Since $\lambda$ is a $B(\mathcal{H}_{n})$-valued finite nc measure on $K$, $\sum_{1 \leq m \leq \aleph_{0}} \lambda_{m}(K_{m})(I_{m}) \in B(\mathcal{H}_{n})$. 
Therefore, for any finite subset $F \subset \mathbb{N} \cup \{\aleph_{0}\}$, we have 
\begin{align*}
0 \leq \sum_{m \in F} \int_{K_{m}} f \, d\lambda_{m} \leq \|f\| \sum_{1 \leq m \leq \aleph_{0}} \lambda_{m}(K_{m})(I_{m}). 
\end{align*}
Hence, we define the {\it integral} of $f$ with respect to $\lambda$ by 
\begin{equation}\label{intofpos}
\int_{K} f\, d\lambda:=\sum_{1 \leq m \leq \aleph_{0}}\int_{K_{m}} f\, d\lambda_{m} 
\end{equation}
for $f \in C(K)_{+}$. 
We are now in a position to define the integral of functions in $C(K)$. 
For a self-adjoint $g \in C(K)_{\rm sa}$, we write $g_{+}$ and $g_{-}$ for the positive part and negative part of $g$, respectively. 

\begin{dfn}[{\cite[Definition 10.3.6]{DK25}}]
Let $K$ be a compact nc convex set such that $A(K)$ is separable 
and let $\lambda=\{\lambda_{m}\}_{1 \leq m \leq \aleph_{0}}$ be an admissible $B(\mathcal{H}_{n})$-valued finite nc measure on $K$. 
For $f \in C(K)$, we define the integral of $f$ with respect to $\lambda$ by 
\[
\int_{K} f \, d\lambda
=
\int_{K} \left({\rm Re} \, f\right)_{+} \, d\lambda-\int_{K} \left({\rm Re} \, f\right)_{-} \, d\lambda
+i \left(\int_{K} \left({\rm Im} \, f\right)_{+} \, d\lambda-\int_{K} \left({\rm Im} \, f\right)_{-} \, d\lambda\right). 
\]
All four integrands on the right-hand side belong to $C(K)_{+}$, 
so the four integrals are well defined by \eqref{intofpos}. 
\end{dfn}

\begin{dfn}[{\cite[Definition 10.3.6]{DK25}}]\label{lambdarepresent}
Let $K$ be a compact nc convex set such that $A(K)$ is separable 
and let $\lambda=\{\lambda_{m}\}_{1 \leq m \leq \aleph_{0}}$ be an admissible $B(\mathcal{H}_{n})$-valued finite nc measure on $K$. 
We say that $\lambda$ represents a point $x \in K_{n}$ if 
\[
a(x)=\int_{K} a\, d\lambda
\]
for all $a \in A(K)$. 
\end{dfn}

The next noncommutative integral representation theorem plays a key role in the proof of our main result. 

\begin{thm}[{\cite[Theorem 10.3.11]{DK25}}]\label{ncintrepn}
Let $K$ be a compact nc convex set such that $A(K)$ is separable. 
For each $1 \leq n \leq \aleph_{0}$ and each $x \in K_{n}$, 
there exists an admissible $B(\mathcal{H}_{n})$-valued nc probability measure $\lambda$ on $K$ that represents $x$ and is supported in $\partial K$. 
In particular, 
\[
a(x)=\int_{K} a\,d\lambda
\]
for all $a \in A(K)$. 
\end{thm}


\section{Multivariate Operator Means and States on the universal $C^{\ast}$-algebra}

In the introduction, we focused on the weights in the Kubo--Ando integral representation. 
We now turn our attention to the representing measure. 
Let $\sigma$ be a Kubo--Ando operator mean and let $\nu$ be the Borel probability measure on $[0,1]$ associated with the mean $\sigma$. 
By the Riesz--Markov--Kakutani theorem \cite[Theorem 2.14]{Rud87}, we may identify $\nu$ with the state $\varphi_{\nu}$ on $C([0,1])$ given by
\[
\varphi_{\nu}(f):=\int_{[0,1]} f(t) \, d\nu(t)
\]
for every $f \in C([0,1])$. 
Recall that we defined $\omega_{1}, \omega_{2} \in C([0,1])$ by $\omega_{1}(s)=1-s$ and $\omega_{2}(s)=s$, respectively in the introduction. 
Then, for every $n \in \mathbb{N}$ and any $A, B \in \mathcal{P}_{n}$, the Kubo--Ando integral representation can be rewritten as
\[
A \sigma B
=\int_{[0,1]}((1-t)A^{-1}+tB^{-1})^{-1} \, d\nu(t)
=(\varphi_{\nu} \otimes {\rm id}_{B(\mathcal{H}_{n})})\left[\left(\omega_{1} \otimes A^{-1}+\omega_{2} \otimes B^{-1}\right)^{-1}\right].
\]
As we will see in Section 6, $C([0,1])$ can be identified with $C^{\ast}_{u}(\mathbb{C}^{2})$ in such a way that $\omega_{1}$ and $\omega_{2}$ correspond to its canonical generators. 

Motivated by this observation, our first goal is, for each $M \in \mathfrak{M}_{d}$, to construct a state $\varphi_{M}$ on $C^{\ast}_{u}(\mathbb{C}^{d})$ such that
\[
M(A_{1}, \ldots, A_{d})=(\varphi_{M} \otimes \mathrm{id}_{B(\mathcal{H}_{n})})\left[\left(\sum_{i=1}^{d} \omega_{i} \otimes A_{i}^{-1}\right)^{-1}\right]
\]
for every $1 \leq n \leq \aleph_{0}$ and every $d$-tuple $(A_{1}, \cdots, A_{d}) \in (\mathcal{P}_{n})^{d}$, 
where the inverse is taken in the minimal tensor product $C^{\ast}_{u}(\mathbb{C}^{d}) \otimes_{\min} B(\mathcal{H}_{n})$. 
Lemma \ref{compression} establishes this representation at every finite level, and Lemma \ref{frommeantostate} extends the representation to the countably infinite level. 

We begin with a technical lemma needed in Lemma \ref{compression} to define the state $\varphi_{M}$ on $C^{\ast}_{u}(\mathbb{C}^{d})$. 


\begin{lem}\label{lemoflem}
Let $n \in \mathbb{N}$, let $(A_{1}, \cdots, A_{d}) \in (M_{n}(\mathbb{C})_{++})^{d}$ and let $v, w \in \mathbb{C}^{n} \backslash \{0\}$. 
If there exists a $d$-tuple $(H_{1}, \cdots, H_{d}) \in (M_{n}(\mathbb{C})_{+})^{d}$ such that 
\[
\sum_{i=1}^{d} A_{i}^{-1}H_{i}=vw^{\ast}, 
\]
then there exist an integer $r$ with $1 \leq r \leq n$, a $d$-tuple $(W_{1}, \cdots, W_{d}) \in (M_{r}(\mathbb{C})_{+})^{d}$ 
with $\sum_{i=1}^{d} W_{i}=I_{r}$ and a vector $\xi \in \mathbb{C}^{r}$ such that 
\[
w=V_{\xi, n}^{\ast}\left(\sum_{i=1}^{d} W_{i} \otimes A_{i}^{-1}\right)^{-1}V_{\xi, n}v, 
\] 
where $V_{\xi, n} : \mathbb{C}^{n} \to \mathbb{C}^{r} \otimes \mathbb{C}^{n}$ is the linear map defined by $V_{\xi, n}\eta=\xi \otimes \eta$ for any $\eta \in \mathbb{C}^{n}$. 
\end{lem}

\begin{proof}
Fix a $d$-tuple $(H_{1}, \cdots, H_{d}) \in (M_{n}(\mathbb{C})_{+})^{d}$ satisfying $\sum_{i=1}^{d} A_{i}^{-1}H_{i}=vw^{\ast}$. 
Let
\[
\sum_{i=1}^{d} H_{i}=\sum_{j=1}^{r}\lambda_{j}v_{j}v_{j}^{\ast}
\]
be the spectral decomposition of $\sum_{i=1}^{d} H_{i}$, 
where $\lambda_{1}, \cdots, \lambda_{r}$ are the nonzero eigenvalues, counted with multiplicity, 
and $v_{1}, \cdots, v_{r}$ are corresponding orthonormal eigenvectors.
Put
\[
R:=[\sqrt{\lambda_{1}}v_{1} \ \cdots \ \sqrt{\lambda_{r}}v_{r}] \in M_{n, r}(\mathbb{C}).
\]
Then $\sum_{i=1}^{d}H_i=RR^{\ast}$. 
It is easy to see that $R$ is injective.
Since $0 \leq H_{i} \leq RR^{\ast}$ for each $i=1, \cdots, d$,
we have $\ker R^{\ast} \subset \bigcap_{i=1}^d\ker H_i$. 
Since $v \neq 0$ and $\sum_{i=1}^{d} A_{i}^{-1}H_{i}=vw^{\ast}$, we have
$\bigcap_{i=1}^{d}\ker H_{i} \subset \ker(vw^{\ast})=\ker(w^{\ast})$.
Here, we regard $w^{\ast}$ as a linear map $\mathbb{C}^{n} \to \mathbb{C}$.
Hence, it follows that $\ker R^{\ast} \subset \ker(w^{\ast})$, which is equivalent to $w \in {\rm ran}R$ .
Thus, there exists $\xi=[\xi_{1}, \cdots, \xi_{r}]^{\rm T} \in \mathbb{C}^{r}$ such that $w=R\overline{\xi}$, 
where $\overline{\xi}$ denotes the vector $[\overline{\xi_{1}}, \cdots, \overline{\xi_{r}}]^{\rm T}$.
Since $R$ is injective, $R^{\ast}R \in M_{r}(\mathbb{C})_{+}$ is invertible.
Set
\[
W_{i}:=\left((R^{\ast}R)^{-1}R^{\ast}H_{i}R(R^{\ast}R)^{-1}\right)^{\rm T}
\]
for each $i=1, \cdots, d$.
It is clear that each $W_{i}$ is positive semidefinite. 
Moreover,
\begin{align*}
\sum_{i=1}^d W_{i}
&=\left((R^{\ast}R)^{-1}R^{\ast}\left(\sum_{i=1}^{d} H_{i}\right)R(R^{\ast}R)^{-1}\right)^{\rm T} \\
&=\left((R^{\ast}R)^{-1}R^{\ast}(RR^{\ast})R(R^{\ast}R)^{-1}\right)^{\rm T} \\
&=I_{r}.
\end{align*}
The inclusion $\ker R^{\ast} \subset \ker H_{i}$ implies that ${\rm ran}H_{i} \subset {\rm ran}R$ for all $i=1, \cdots, d$.
Since $R(R^{\ast}R)^{-1}R^{\ast}$ is the orthogonal projection onto ${\rm ran}R$ and each $H_{i}$ is self-adjoint,
we obtain
\begin{equation}\label{RWR}
RW_{i}^{\rm T}R^{\ast}
=R\left((R^{\ast}R)^{-1}R^{\ast}H_{i}R(R^{\ast}R)^{-1}\right)R^{\ast} 
=H_{i}
\end{equation}
for each $i=1, \cdots, d$.
By assumption and $\eqref{RWR}$, it follows that
\begin{align*}
\left(\sum_{i=1}^{d} A_{i}^{-1}RW_{i}^{\rm T}\right)R^{\ast}
=\sum_{i=1}^{d} A_{i}^{-1}H_{i} 
=vw^{\ast} 
=v(R\overline{\xi})^{\ast}=v\xi^{\rm T}R^{\ast}.
\end{align*}
The surjectivity of $R^{\ast}$ yields
\begin{equation}\label{sumARW}
\sum_{i=1}^{d} A_{i}^{-1}RW_{i}^{\rm T}
=v\xi^{\rm T}.
\end{equation}
Let $\{e_{1}, \cdots, e_{r}\}$ be the standard basis of $\mathbb{C}^{r}$. 
Let $w_{k, \ell}^{(i)}$ denote the $(k, \ell)$-entry of $W_{i}$. 
Using $\eqref{sumARW}$, we obtain
\begin{align*}
\left(\sum_{i=1}^{d} W_{i} \otimes A_{i}^{-1}\right)\left(\sum_{\ell=1}^{r} e_{\ell} \otimes Re_{\ell}\right) 
&=\sum_{i=1}^{d} \sum_{\ell=1}^{r} W_{i}e_{\ell} \otimes A_{i}^{-1}Re_{\ell} \\
&=\sum_{i=1}^{d} \sum_{\ell=1}^{r} \left(\left(\sum_{k=1}^{r} w_{k, \ell}^{(i)}e_{k}\right) \otimes A_{i}^{-1}Re_{\ell}\right) \\
&=\sum_{i=1}^{d} \sum_{\ell=1}^{r} \sum_{k=1}^{r} \left(e_{k} \otimes A_{i}^{-1}R\left(w_{k, \ell}^{(i)}e_{\ell}\right)\right) \\
&=\sum_{k=1}^{r} \sum_{i=1}^{d} \left(e_{k} \otimes \left(\sum_{\ell=1}^{r} A_{i}^{-1}R\left(w_{k, \ell}^{(i)}e_{\ell}\right)\right)\right) \\
&=\sum_{k=1}^{r} \left(e_{k} \otimes\left(\sum_{i=1}^{d} A_{i}^{-1}RW_{i}^{\rm T}e_{k}\right)\right) \\
&=\sum_{k=1}^{r} \left(e_{k} \otimes v\xi^{\rm T}e_{k}\right)=\xi \otimes v=V_{\xi, n}v.
\end{align*}
Thus, 
\begin{equation}\label{sumell}
\sum_{\ell=1}^{r} e_{\ell} \otimes Re_{\ell}=\left(\sum_{i=1}^{d} W_{i} \otimes A_{i}^{-1}\right)^{-1}V_{\xi, n}v.
\end{equation}
Note that $(\max_{i}\|A_{i}\|)^{-1}>0$ and $\sum_{i=1}^{d} W_{i} \otimes A_{i}^{-1} \geq (\max_{i}\|A_{i}\|)^{-1}(I_{r} \otimes I_{n})$. 
It is easily seen that $V_{\xi, n}^{\ast}(e_{i} \otimes Re_{i})=\overline{\xi_{i}}Re_{i}$ for each $i=1, \cdots, r$.
Then, by $\eqref{sumell}$,
\begin{align*}
w=R\overline{\xi}
=\sum_{i=1}^{r}\overline{\xi_{i}}Re_{i}
=V_{\xi, n}^{\ast}\left(\sum_{i=1}^{r} e_{i} \otimes Re_{i}\right)
=V_{\xi, n}^{\ast}\left(\sum_{i=1}^{d} W_{i} \otimes A_{i}^{-1}\right)^{-1}V_{\xi, n}v, 
\end{align*}
which completes the proof. 
\end{proof}



\begin{lem}\label{compression}
Let $M \in \mathfrak{M}_{d}$ and let $\kappa : \mathbb{C}^{d} \to C_{u}^{\ast}(\mathbb{C}^{d})$ be the canonical unital completely isometric embedding. 
Set $\omega_{i}:=\kappa(e_{i})$ for all $i=1, \cdots, d$, where $e_{1}, \cdots, e_{d}$ denote the standard basis of $\mathbb{C}^{d}$. 
Then there exist a state on $\varphi_{M}$ on $C_{u}^{\ast}(\mathbb{C}^{d})$, a separable Hilbert space $\mathcal{K}_{M}$, 
a $d$-tuple $W_{M}=(W_{1, M}, \cdots, W_{d, M}) \in (B(\mathcal{K}_{M})_{+})^{d}$ satisfying $\sum_{i=1}^{d} W_{i, M}=I_{\mathcal{K}_{M}}$ 
and a unit vector $\xi_{M} \in \mathcal{K}_{M}$ 
such that 
\[
M(A_{1}, \cdots, A_{d})
=(\varphi_{M} \otimes {\rm id}_{M_{n}(\mathbb{C})})\left[\left(\sum_{i=1}^{d} \omega_{i} \otimes A_{i}^{-1}\right)^{-1}\right] 
=V_{\xi_{M}, n}^{\ast}\left(\sum_{i=1}^{d} W_{i, M} \otimes A_{i}^{-1}\right)^{-1}V_{\xi_{M}, n}
\]
for any $n \in \mathbb{N}$ and any $(A_{1}, \cdots, A_{d}) \in (\mathcal{P}_{n})^{d}$, 
where $V_{\xi_{M}, n} : \mathcal{H}_{n} \hookrightarrow \mathcal{K}_{M} \otimes \mathcal{H}_{n}$ is an isometric embedding defined by $V_{\xi_{M}, n}\eta=\xi_{M} \otimes \eta$ for all $\eta \in \mathcal{H}_{n}$. 
\end{lem}

\begin{proof}
Fix $n \in \mathbb{N}$. 
Choose an orthonormal basis of $\mathcal{H}_{n}$ to  
identify $\mathcal{H}_{n}$ with $\mathbb{C}^{n}$ and $B(\mathcal{H}_{n})$ with $M_{n}(\mathbb{C})$. 

Fix a $d$-tuple $(A_{1}, \cdots, A_{d}) \in (M_{n}(\mathbb{C})_{++})^{d}$.
For a matrix $X$, we write ${\rm Re}(X)$ for $(X+X^{\ast})/2$.
Let $T \in M_{n}(\mathbb{C})$.
We first show that if ${\rm Re}(TA_{i}^{-1}) \geq 0$ for all $i=1, \cdots, d$, then ${\rm Re}(M(A_{1}, \cdots, A_{d})T) \geq 0$.
Suppose that ${\rm Re}(TA_{i}^{-1}) \geq 0$ for all $i=1, \cdots, d$.
Then,
\[
{\rm Re}(A_{i}T)
=\frac{1}{2}(A_{i}T+T^{\ast}A_{i})
=\frac{1}{2}A_{i}(TA_{i}^{-1}+A_{i}^{-1}T^{\ast})A_{i}
=A_{i} {\rm Re}(TA_{i}^{-1})A_{i} \geq 0
\]
for every $i=1, \cdots, d$.
For any $t>0$ with $t\|T\|<1$, $I_{n} \pm tT$ are invertible.
Observe that
\[
(I_{n}+tT)^{\ast}A_{i}(I_{n}+tT)-(I_{n}-tT)^{\ast}A_{i}(I_{n}-tT)=4t {\rm Re}(A_{i}T) \geq 0
\]
for every $i=1, \cdots, d$.
Hence, (M1) and (M2) yield
\begin{align*}
(I_{n}-tT)^{\ast}M(A_{1}, \cdots, A_{d})(I_{n}-tT)
&=M\left((I_{n}-tT)^{\ast}A_{1}(I_{n}-tT), \cdots, (I_{n}-tT)^{\ast}A_{d}(I_{n}-tT)\right) \\
& \leq M\left((I_{n}+tT)^{\ast}A_{1}(I_{n}+tT), \cdots, (I_{n}+tT)^{\ast}A_{d}(I_{n}+tT)\right) \\
&=(I_{n}+tT)^{\ast}M(A_{1}, \cdots, A_{d})(I_{n}+tT),
\end{align*}
which is equivalent to $4t {\rm Re}(M(A_{1}, \cdots, A_{d})T) \geq 0$.

Next we will show that for any $v \in \mathbb{C}^{n}$, there exist $S_{1}, \cdots, S_{d} \in M_{n}(\mathbb{C})_{+}$ such that
\[
\sum_{i=1}^{d} A_{i}^{-1}S_{i}=v(M(A_{1}, \cdots, A_{d})v)^{\ast}.
\]
Consider $M_{n}(\mathbb{C})$ as a real vector space and set
\[
\mathcal{C}:=\left\{\sum_{i=1}^{d} A_{i}^{-1}S_{i} : S_{1}, \cdots, S_{d} \in M_{n}(\mathbb{C})_{+}\right\} \subset M_{n}(\mathbb{C}).
\]
It is immediate that $\mathcal{C}$ is a convex cone containing the zero matrix.
We show that $\mathcal{C}$ is closed.
Suppose that a sequence $\left\{\sum_{i=1}^{d} A_{i}^{-1}S_{i}^{(k)}\right\}_{k \in \mathbb{N}}$ in $\mathcal{C}$ converges to $X \in M_{n}(\mathbb{C})$ as $k \to \infty$.
Since $A_{1}, \cdots, A_{d}$ are positive-definite matrices, there exists $\delta>0$ such that $A_{i}^{-1} \geq \delta I_{n}$ for all $i=1, \cdots, d$.
Thus, it follows that
\[
{\rm Tr}\left(\sum_{i=1}^{d} A_{i}^{-1}S_{i}^{(k)}\right)
=\sum_{i=1}^{d} {\rm Tr}\left((S_{i}^{(k)})^{1/2}A_{i}^{-1}(S_{i}^{(k)})^{1/2}\right) 
\geq \delta \sum_{i=1}^{d} {\rm Tr}(S_{i}^{(k)}) 
\geq \delta \sum_{i=1}^{d} \|S_{i}^{(k)}\|.
\]
Thus the sequence of tuples $(S_{1}^{(k)}, \cdots, S_{d}^{(k)})$ is bounded.
Passing to a common subsequence,
we may assume that $S_{i}^{(k)} \to S_{i} \in M_{n}(\mathbb{C})_{+}$ for every $i$. 
Therefore, we obtain $X=\sum_{i=1}^{d} A_{i}^{-1}S_{i}$, which means that $\mathcal{C}$ is closed.

Suppose, for a contradiction, that there exists $v \in \mathbb{C}^{n}$ such that $v(M(A_{1}, \cdots, A_{d})v)^{\ast} \notin \mathcal{C}$. 
By the Riesz representation theorem, every real-linear functional $\varphi$ on $M_{n}(\mathbb{C})$ has the form $\varphi(X)={\rm Re} {\rm Tr}(DX)$ for some $D \in M_{n}(\mathbb{C})$.
By the Hahn--Banach separation theorem, there exists $D \in M_{n}(\mathbb{C})$ such that ${\rm Re} {\rm Tr}(DY) \geq 0$ for all $Y \in \mathcal{C}$ and
\begin{equation}\label{separation}
{\rm Re} {\rm Tr}\left(Dv(M(A_{1}, \cdots, A_{d})v)^{\ast}\right) < 0.
\end{equation}
Note that $A_{i}^{-1}xx^{\ast} \in \mathcal{C}$ for every $i=1, \cdots, d$ and every $x \in \mathbb{C}^{n}$. 
Then, we have
\[
x^{\ast} {\rm Re}(DA_{i}^{-1})x
={\rm Re} {\rm Tr}\left(D(A_{i}^{-1}xx^{\ast})\right)
\geq 0
\]
for every $i=1, \cdots, d$ and every $x \in \mathbb{C}^{n}$. In other words, ${\rm Re}(DA_{i}^{-1}) \geq 0$ for every $i=1, \cdots, d$.
Then, as shown above, it follows that
\begin{equation}\label{positiveMD}
{\rm Re}(M(A_{1}, \cdots, A_{d})D) \geq 0.
\end{equation}
By $\eqref{positiveMD}$, we have
\begin{align*}
{\rm Re} {\rm Tr}\left(Dv(M(A_{1}, \cdots, A_{d})v)^{\ast}\right) 
={\rm Re} {\rm Tr}\left(v^{\ast}M(A_{1}, \cdots, A_{d})Dv\right) 
&={\rm Re}\left(v^{\ast}M(A_{1}, \cdots, A_{d})Dv\right) \\
&=v^{\ast} {\rm Re}(M(A_{1}, \cdots, A_{d})D)v \\
& \geq 0, 
\end{align*}
a contradiction to $\eqref{separation}$, and therefore, for any $v \in \mathbb{C}^{n}$, there exist $S_{1}, \cdots, S_{d} \in M_{n}(\mathbb{C})_{+}$ such that
\[
\sum_{i=1}^{d} A_{i}^{-1}S_{i}=v(M(A_{1}, \cdots, A_{d})v)^{\ast}.
\]
Put
\[
\mathcal{S}:
=\left\{
(1_{C_{u}^{\ast}(\mathbb{C}^{d})} \otimes u^{\ast})\left(\sum_{i=1}^{d} \omega_{i} \otimes A_{i}^{-1}\right)^{-1}(1_{C_{u}^{\ast}(\mathbb{C}^{d})} \otimes v) :  
n \in \mathbb{N},  (A_{1}, \cdots, A_{d}) \in (\mathcal{P}_{n})^{d}, u, v \in \mathbb{C}^{n}
\right\}.
\]
Note that $\sum_{i=1}^{d} \omega_{i} \otimes A_{i}^{-1} \geq (\max_{i}\|A_{i}\|)^{-1}(1_{C_{u}^{\ast}(\mathbb{C}^{d})} \otimes I_{n})$. 
The space $\mathcal{S}$ is a unital self-adjoint subspace of $C_{u}^{\ast}(\mathbb{C}^{d})$.
Indeed, for
\[
(1_{C_{u}^{\ast}(\mathbb{C}^{d})} \otimes u_{1}^{\ast})\left(\sum_{i=1}^{d} \omega_{i} \otimes A_{i}^{-1}\right)^{-1}(1_{C_{u}^{\ast}(\mathbb{C}^{d})} \otimes v_{1}) \in \mathcal{S}
\]
and
\[
(1_{C_{u}^{\ast}(\mathbb{C}^{d})} \otimes u_{2}^{\ast})\left(\sum_{i=1}^{d} \omega_{i} \otimes B_{i}^{-1}\right)^{-1}(1_{C_{u}^{\ast}(\mathbb{C}^{d})} \otimes v_{2}) \in \mathcal{S},
\]
their sum is
\[
(1_{C_{u}^{\ast}(\mathbb{C}^{d})} \otimes (u_{1} \oplus u_{2})^{\ast})
\left(\sum_{i=1}^{d} \omega_{i} \otimes (A_{i} \oplus B_{i})^{-1}\right)^{-1}(1_{C_{u}^{\ast}(\mathbb{C}^{d})} \otimes (v_{1} \oplus v_{2})),
\]
which belongs to $\mathcal{S}$.
The space $\mathcal{S}$ also contains the identity and is closed under scalar multiplication and taking adjoints.

Fix $n \in \mathbb{N}$, a $d$-tuple $(A_{1}, \cdots, A_{d}) \in (M_{n}(\mathbb{C})_{++})^{d}$ and $v \in \mathbb{C}^{n} \setminus \{0\}$.
As shown above, there exists a $d$-tuple $(S_{1}, \cdots, S_{d}) \in (M_{n}(\mathbb{C})_{+})^{d}$ such that
\[
\sum_{i=1}^{d} A_{i}^{-1}S_{i}=v(M(A_{1}, \cdots, A_{d})v)^{\ast}.
\]
Moreover, by Lemma $\ref{lemoflem}$, 
there exist an integer $r$ with $1 \leq r \leq n$, a $d$-tuple $(W_{1}, \cdots, \allowbreak W_{d}) \in (M_{r}(\mathbb{C})_{+})^{d}$ with $\sum_{i=1}^{d} W_{i}=I_{r}$ 
and a vector $\xi \in \mathbb{C}^{r}$ such that
\[
M(A_{1}, \cdots, A_{d})v=V_{\xi, n}^{\ast}\left(\sum_{i=1}^{d} W_{i} \otimes A_{i}^{-1}\right)^{-1}V_{\xi, n}v.
\]
The map $\mathbb{C}^{d} \to M_{r}(\mathbb{C})$ given by $e_{i} \mapsto W_{i}$ is unital completely positive as seen in Subsection 3.2. 
Thus, by the universal property of $C_{u}^{\ast}(\mathbb{C}^{d})$, 
there exists a $\ast$-homomorphism $\pi_{W} : C_{u}^{\ast}(\mathbb{C}^{d}) \to M_{r}(\mathbb{C})$ such that $\pi_{W}(\omega_{i})=W_{i}$ for all $i=1, \cdots, d$.
Hence, for any $u \in \mathbb{C}^{n}$,
\begin{equation}\label{matrixelement}
\begin{aligned}
u^{\ast}M(A_{1}, \cdots, A_{d})v
&=u^{\ast}V_{\xi, n}^{\ast}\left(\sum_{i=1}^{d} W_{i} \otimes A_{i}^{-1}\right)^{-1}V_{\xi, n}v \\
&=(V_{\xi, n}u)^{\ast}\left(\sum_{i=1}^{d} W_{i} \otimes A_{i}^{-1}\right)^{-1}V_{\xi, n}v \\
&=(\xi^{\ast} \otimes u^{\ast})\left(\sum_{i=1}^{d} W_{i} \otimes A_{i}^{-1}\right)^{-1}(\xi \otimes v) \\
&=\xi^{\ast}\pi_{W}\left((1_{C_{u}^{\ast}(\mathbb{C}^{d})} \otimes u^{\ast})\left(\sum_{i=1}^{d} \omega_{i} \otimes A_{i}^{-1}\right)^{-1}(1_{C_{u}^{\ast}(\mathbb{C}^{d})} \otimes v)\right)\xi. 
\end{aligned}
\end{equation}
We remark that $\pi_{W}$ and $\xi$ depend on the $d$-tuple $(A_{1}, \cdots, A_{d})$ and the vector $v$. 

We define a state $\psi_{M}$ on $\mathcal{S}$ by
\[
\psi_{M}\left((1_{C_{u}^{\ast}(\mathbb{C}^{d})} \otimes u^{\ast})\left(\sum_{i=1}^{d} \omega_{i} \otimes A_{i}^{-1}\right)^{-1}(1_{C_{u}^{\ast}(\mathbb{C}^{d})} \otimes v)\right)
:=u^{\ast}M(A_{1}, \cdots, A_{d})v.
\]
We will show that $\psi_{M}$ is well defined. 
For $m, n \in \mathbb{N}$, $(A_{1}, \cdots, A_{d}) \in (M_{m}(\mathbb{C})_{++})^{d}$, $(B_{1}, \cdots, B_{d}) \in (M_{n}(\mathbb{C})_{++})^{d}$, 
$v_{1}, u_{1} \in \mathbb{C}^{m}$ and $v_{2}, u_{2} \in \mathbb{C}^{n}$, 
suppose that 
\begin{align*}
(1_{C_{u}^{\ast}(\mathbb{C}^{d})} &\otimes u_{1}^{\ast})\left(\sum_{i=1}^{d} \omega_{i} \otimes A_{i}^{-1}\right)^{-1}(1_{C_{u}^{\ast}(\mathbb{C}^{d})} \otimes v_{1}) \\
&=
(1_{C_{u}^{\ast}(\mathbb{C}^{d})} \otimes u_{2}^{\ast})\left(\sum_{i=1}^{d} \omega_{i} \otimes B_{i}^{-1}\right)^{-1}(1_{C_{u}^{\ast}(\mathbb{C}^{d})} \otimes v_{2}). 
\end{align*}
We may assume that $v_{1} \oplus v_{2} \neq 0$; otherwise the assertion is trivial. 
Applying the same calculation in $\eqref{matrixelement}$ 
to the $d$-tuple $(A_{1} \oplus B_{1} , \cdots, A_{d} \oplus B_{d}) \in (M_{m+n}(\mathbb{C})_{++})^{d}$ and the vector $v_{1} \oplus v_{2} \in \mathbb{C}^{m+n}$, 
we obtain an integer $q$ with $1 \leq q \leq m+n$, a $\ast$-homomorphism $\rho : C_{u}^{\ast}(\mathbb{C}^{d}) \to M_{q}(\mathbb{C})$ and a vector $\eta \in \mathbb{C}^{q}$. 
The same computation as in $\eqref{matrixelement}$ yields 
\begin{equation}\label{welldefinednessofpsiM}
\begin{aligned}
(u_{1} &\oplus (-u_{2}))^{\ast}M(A_{1} \oplus B_{1} , \cdots, A_{d} \oplus B_{d})(v_{1} \oplus v_{2}) \\
&=
\eta^{\ast}
\rho\left(
(1_{C_{u}^{\ast}(\mathbb{C}^{d})} \otimes (u_{1} \oplus (-u_{2}))^{\ast})
\left(\sum_{i=1}^{d} \omega_{i} \otimes (A_{i} \oplus B_{i})^{-1}\right)^{-1}
(1_{C_{u}^{\ast}(\mathbb{C}^{d})} \otimes (v_{1} \oplus v_{2}))
\right)\eta.
\end{aligned}
\end{equation}
The left-hand side of $\eqref{welldefinednessofpsiM}$ is 
\[
u_{1}^{\ast}M(A_{1}, \cdots, A_{d})v_{1}-u_{2}^{\ast}M(B_{1}, \cdots, B_{d})v_{2}
\]
by (M5) and, by assumption, the right-hand side is $\eta^{\ast}\rho(0)\eta=0$. 
Thus, $\psi_{M}$ is well defined. 
The linearity of $\psi_{M}$ follows from a similar argument and (M5). 
The positivity of $\psi_{M}$ follows immediately from $\eqref{matrixelement}$. 
It is also immediate that (M4) implies $\psi_{M}$ to be unital.
Then, by the Hahn--Banach extension theorem, there exists a linear functional $\varphi_{M}$ on $C_{u}^{\ast}(\mathbb{C}^{d})$ with $\|\varphi_{M}\|=\|\psi_{M}\|=1$ 
such that it extends $\psi_{M}$.
Since $\varphi_{M}(1_{C_{u}^{\ast}(\mathbb{C}^{d})})=\psi_{M}(1_{C_{u}^{\ast}(\mathbb{C}^{d})})=\|\psi_{M}\|=\|\varphi_{M}\|=1$,
$\varphi_{M}$ is also a state on $C_{u}^{\ast}(\mathbb{C}^{d})$.
Then,
\[
\varphi_{M}\left((1_{C_{u}^{\ast}(\mathbb{C}^{d})} \otimes u^{\ast})\left(\sum_{i=1}^{d} \omega_{i} \otimes A_{i}^{-1}\right)^{-1}(1_{C_{u}^{\ast}(\mathbb{C}^{d})} \otimes v)\right)
=u^{\ast}M(A_{1}, \cdots, A_{d})v
\]
holds for all $u, v \in \mathbb{C}^{n}$.
Thus, we obtain
\[
M(A_{1}, \cdots, A_{d})=(\varphi_{M} \otimes {\rm id}_{M_{n}(\mathbb{C})})\left[\left(\sum_{i=1}^{d} \omega_{i} \otimes A_{i}^{-1}\right)^{-1}\right].
\]
Let $(\pi_{M}, \mathcal{K}_{M}, \xi_{M})$ be the GNS triple for $\varphi_{M}$.
Set
\[
W_{i, M}:=\pi_{M}(\omega_{i})
\]
for each $i=1, \cdots, d$.
Then, it follows that
\[
\sum_{i=1}^{d} W_{i, M}=\sum_{i=1}^{d} \pi_{M}(\omega_{i})=\pi_{M}\left(\kappa\left(\sum_{i=1}^{d} e_{i}\right)\right)=I_{\mathcal{K}_{M}}
\]
and
\[
M(A_{1}, \cdots, A_{d})
=(\varphi_{M} \otimes {\rm id}_{M_{n}(\mathbb{C})})\left[\left(\sum_{i=1}^{d} \omega_{i} \otimes A_{i}^{-1}\right)^{-1}\right] 
=V_{\xi_{M}, n}^{\ast}\left(\sum_{i=1}^{d} W_{i, M} \otimes A_{i}^{-1}\right)^{-1}V_{\xi_{M}, n}.
\]
Since $\varphi_{M}$ is a state, we have $\|\xi_{M}\|=1$.
Since $C_{u}^{\ast}(\mathbb{C}^{d})$ is finitely generated and $\xi_{M}$ is cyclic, $\mathcal{K}_{M}$ is separable.
\end{proof}


\begin{rem}
The compression by an isometry in Lemma \ref{compression} already arises in the Kubo--Ando integral representation. 
Let $\sigma$ be a Kubo--Ando operator mean, let $\nu$ be the Borel probability measure on $[0,1]$ that appears in its integral representation 
and let $W_{1}$ and $W_{2}$ be the multiplication operators on $L^{2}([0,1],\nu)$ associated with the functions $\omega_{1}(t)=1-t$ and $\omega_{2}(t)=t$, respectively.
Since $\nu$ is a probability measure, the constant function $1$ is a unit vector.
Thus, we have
\[
A \sigma B
=\int_{[0,1]}\left((1-t)A^{-1}+tB^{-1}\right)^{-1} \, d\nu(t) 
=V_{1, n}^{\ast}\left(W_{1} \otimes A^{-1}+W_{2} \otimes B^{-1}\right)^{-1}V_{1, n}.
\]
In Lemma \ref{compression}, the unit vector $\xi_{M}$ plays the role of the constant function $1$ and 
the operator-valued weighted harmonic mean on the Hilbert space $\mathcal{K}_{M} \otimes \mathcal{H}_{n}$ is compressed to $\mathcal{H}_{n}$ via the isometry $V_{\xi_{M}, n}$.
Such a compression is an nc convex combination with a single term in the sense of Subsection 3.1.
\end{rem}

Let $K_{1}$ denote the state space of $C^{\ast}_{u}(\mathbb{C}^{d})$. 
In the proof of Lemma \ref{compression}, we constructed a state $\psi_{M}$ on $\mathcal{S}$ 
and extended it to a state $\varphi_{M}$ on $C^{\ast}_{u}(\mathbb{C}^{d})$ by the Hahn--Banach theorem.
However, the Hahn--Banach theorem does not guarantee the uniqueness of such an extension.
Thus, it remains to show that the correspondence
\[
\mathfrak{M}_{d} \to K_{1}, \quad M \mapsto \varphi_{M}
\]
is well defined.
We will establish the uniqueness of $\varphi_{M}$ in Lemma \ref{finitelevel}.  

For each state $\varphi$ on $C_{u}^{\ast}(\mathbb{C}^{d})$, 
let $M_{\varphi}$ denote the graded function defined by 
\[
M_{\varphi} : \mathcal{P}^{d} \to \mathcal{P}, \ 
M_{\varphi}(A_{1}, \cdots, A_{d})
:=
\left(\varphi \otimes {\rm id}_{B(\mathcal{H}_{n})}\right)\left[\left(\sum_{i=1}^{d} \omega_{i} \otimes A_{i}^{-1}\right)^{-1}\right]
\]
for every cardinal number $1 \leq n \leq \aleph_{0}$ and every $d$-tuple $(A_{1}, \cdots, A_{d}) \in (\mathcal{P}_{n})^{d}$. 


\begin{lem}\label{finitelevel}
Let $\varphi, \psi$ be states on $C_{u}^{\ast}(\mathbb{C}^{d})$. 
If $M_{\varphi}=M_{\psi}$ on $\coprod_{n \in \mathbb{N}} (\mathcal{P}_{n})^{d}$, 
then $\varphi=\psi$.  
\end{lem}

\begin{proof}
Since $\omega_{1}, \cdots, \omega_{d}$ generate $C_{u}^{\ast}(\mathbb{C}^{d})$, 
it suffices to show that $\varphi(\omega_{m_{1}} \cdots \omega_{m_{r}})=\psi(\omega_{m_{1}} \cdots \omega_{m_{r}})$ holds for all $r \in \mathbb{N}$ and $m_{1}, \cdots, m_{r} \in \{1, \cdots, d\}$. 

Fix $r \in \mathbb{N}$ and a finite sequence $(m_{1}, \cdots, m_{r})$ with $m_{s} \in \{1, \cdots, d\}$ for all $s=1, \cdots, r$. 
Let $\{E_{j, k}\}_{1 \leq j, k \leq r+1}$ be the matrix units of $M_{r+1}(\mathbb{C})$. 
For each $i=1, \cdots, d$, set 
\[
T_{i}:=\sum_{1 \leq s \leq r, \, m_{s}=i} \left(E_{s, s+1}+E_{s+1, s}\right). 
\]
Also set 
\[
B:=\sum_{i=1}^{d} \omega_{i} \otimes T_{i}.  
\]
Choose $t_{0} \in (0, 1)$ so that $t_{0}\max\{\|B\|, \|T_{1}\|, \cdots, \|T_{d}\|\}<1$. 
Recall that $\sum_{i=1}^{d} \omega_{i}=1_{C_{u}^{\ast}(\mathbb{C}^{d})}$. 
Then it follows that 
\begin{equation}\label{NeumannSeries}
\left(\sum_{i=1}^{d} \omega_{i} \otimes \left(I_{r+1}-tT_{i}\right)\right)^{-1}
=\left((1_{C_{u}^{\ast}(\mathbb{C}^{d})} \otimes I_{r+1})-tB\right)^{-1}
=\sum_{l=0}^{\infty}t^{l}B^{l} 
\end{equation}
for all $t \in (0, t_{0})$.
The series on the right-hand side of $\eqref{NeumannSeries}$ converges in the norm topology.  
We write $[X]_{j, k}$ for the $(j, k)$-entry of a matrix $X$. 
Identifying $C_{u}^{\ast}(\mathbb{C}^{d}) \otimes M_{r+1}(\mathbb{C})$ with $M_{r+1}(C_{u}^{\ast}(\mathbb{C}^{d}))$, we obtain 
\begin{align*}
&\left[M_{\varphi}\left(\left(I_{r+1}-tT_{1}\right)^{-1}, \cdots, \left(I_{r+1}-tT_{d}\right)^{-1}\right)\right]_{1, r+1} \\
&=\left[\left(\varphi \otimes {\rm id}_{M_{r+1}(\mathbb{C})}\right)\left[\left(\sum_{i=1}^{d} \omega_{i} \otimes \left(I_{r+1}-tT_{i}\right)\right)^{-1}\right]\right]_{1, r+1} \\
&=\varphi\left(\left[\left(\sum_{i=1}^{d} \omega_{i} \otimes \left(I_{r+1}-tT_{i}\right)\right)^{-1}\right]_{1, r+1}\right) \\
&=\varphi\left(\left[\sum_{l=1}^{\infty}(tB)^{l}\right]_{1, r+1}\right)
=\sum_{l=1}^{\infty}t^{l}\varphi\left(\left[B^{l}\right]_{1, r+1}\right). 
\end{align*}
It is easily seen that $\left[B^{r}\right]_{1, r+1}=\omega_{m_{1}} \cdots \omega_{m_{r}}$. 
By assumption, we have 
\begin{equation}\label{assumptionlemma3}
M_{\varphi}\left(\left(I_{r+1}-tT_{1}\right)^{-1}, \cdots, \left(I_{r+1}-tT_{d}\right)^{-1}\right)
=
M_{\psi}\left(\left(I_{r+1}-tT_{1}\right)^{-1}, \cdots, \left(I_{r+1}-tT_{d}\right)^{-1}\right).  
\end{equation}
Comparing the coefficients of $t^{r}$ in the series for the $(1, r+1)$-entries on both sides of $\eqref{assumptionlemma3}$, 
we obtain $\varphi(\omega_{m_{1}} \cdots \omega_{m_{r}})=\psi(\omega_{m_{1}} \cdots \omega_{m_{r}})$.
\end{proof}


We have shown that the correspondence $M \mapsto \varphi_{M}$ is well defined.
To establish its surjectivity, we now turn our attention to the opposite direction, that is, 
we will construct an operator mean $M_{\varphi} \in \mathfrak{M}_{d}$ from each state $\varphi \in K_{1}$. 


\begin{lem}\label{fromstatetomean}
Let $\varphi$ be a state on $C_{u}^{\ast}(\mathbb{C}^{d})$ 
and let $\kappa : \mathbb{C}^{d} \to C_{u}^{\ast}(\mathbb{C}^{d})$ be the canonical unital completely isometric embedding. 
Set $\omega_{i}:=\kappa(e_{i})$ for all $i=1, \cdots, d$, where $e_{1}, \cdots, e_{d}$ denote the standard basis of $\mathbb{C}^{d}$. 
Then the graded function defined by 
\[
M_{\varphi} : \mathcal{P}^{d} \to \mathcal{P}, \quad  
M_{\varphi}(A_{1}, \cdots, A_{d})
:=
\left(\varphi \otimes {\rm id}_{B(\mathcal{H}_{n})}\right)\left[\left(\sum_{i=1}^{d} \omega_{i} \otimes A_{i}^{-1}\right)^{-1}\right]
\]
for every cardinal number $1 \leq n \leq \aleph_{0}$ and every $d$-tuple $(A_{1}, \cdots, A_{d}) \in (\mathcal{P}_{n})^{d}$ 
belongs to $\mathfrak{M}_{d}$, 
where the inverse on the right-hand side is taken in the minimal tensor product $C_{u}^{\ast}(\mathbb{C}^{d}) \otimes_{\min} B(\mathcal{H}_{n})$. 
\end{lem}

\begin{proof}
Let $(\pi_{\varphi}, \mathcal{K}_{\varphi}, \xi_{\varphi})$ be the GNS triple of $\varphi$. 
Fix a cardinal number $1 \leq n \leq \aleph_{0}$ and a $d$-tuple $(A_{1}, \cdots, A_{d}) \in (\mathcal{P}_{n})^{d}$. 
Since $(A_{1}, \cdots, A_{d}) \in (\mathcal{P}_{n})^{d}$, 
there exist $a, b>0$ such that $aI_{n} \leq A_{i} \leq bI_{n}$ for all $i=1, \cdots, d$, 
and hence, it follows that 
\[
a(I_{\mathcal{K}_{\varphi}} \otimes I_{n}) \leq \left(\sum_{i=1}^{d} \pi_{\varphi}(\omega_{i}) \otimes A_{i}^{-1}\right)^{-1} \leq b(I_{\mathcal{K}_{\varphi}} \otimes I_{n}), 
\]
where the inverse is taken in the minimal tensor product $B(\mathcal{K}_{\varphi}) \otimes_{\min} B(\mathcal{H}_{n})$. 
Thus 
\[
aI_{n} \leq M_{\varphi}(A_{1}, \cdots, A_{d}) \leq bI_{n}
\]
holds. 
In particular, $M_{\varphi}(A_{1}, \cdots, A_{d}) \in \mathcal{P}_{n}$. 

The operator $V _{\xi_{\varphi}, n} : \mathcal{H}_{n} \to \mathcal{K}_{\varphi} \otimes \mathcal{H}_{n}$ defined by $V_{\xi_{\varphi}, n}\eta:=\xi_{\varphi} \otimes \eta$ is an isometry 
because $\xi_{\varphi}$ is a unit vector.   
Moreover, $\pi_{\varphi}(\omega_{i}) \geq 0$ for every $i=1, \cdots, d$ and $\sum_{i=1}^{d} \pi_{\varphi}(\omega_{i})=I_{\mathcal{K}_{\varphi}}$.  
We also have 
\begin{align*} 
M_{\varphi}(A_{1}, \cdots, A_{d})=V_{\xi_{\varphi}, n}^{\ast}\left(\sum_{i=1}^{d} \pi_{\varphi}(\omega_{i}) \otimes A_{i}^{-1}\right)^{-1}V_{\xi_{\varphi}, n}. 
\end{align*}

It is easy to verify that $M_{\varphi}$ satisfies (M1), (M2), (M3) and (M4). 
We will see that $M_{\varphi}$ satisfies (M5). 
Let $\{(A_{1}^{(\lambda)}, \cdots, A_{d}^{(\lambda)}) \in (\mathcal{P}_{n_{\lambda}})^{d} : \lambda \in \Lambda\}$ be a family, finite or countably infinite, such that 
$\left(\bigoplus_{\lambda \in \Lambda}A_{1}^{(\lambda)}, \cdots, \bigoplus_{\lambda \in \Lambda}A_{d}^{(\lambda)}\right) \in \mathcal{P}^{d}$. 
Since $\mathcal{K}_{\varphi} \otimes \left(\bigoplus_{\lambda \in \Lambda} \mathcal{H}_{n_{\lambda}}\right)$ is naturally identified with $\bigoplus_{\lambda \in \Lambda} \left(\mathcal{K}_{\varphi} \otimes \mathcal{H}_{n_{\lambda}}\right)$, 
\[
\left(\sum_{i=1}^{d} \pi_{\varphi}(\omega_{i}) \otimes \left(\bigoplus_{\lambda \in \Lambda}\left(A_{i}^{(\lambda)}\right)^{-1}\right) \right)^{-1} 
\in 
B\left(\mathcal{K}_{\varphi}\right) \otimes_{\min} B\left(\bigoplus_{\lambda \in \Lambda} \mathcal{H}_{n_{\lambda}}\right) 
\]
is identified with 
\[
\bigoplus_{\lambda \in \Lambda} \left(\sum_{i=1}^{d} \pi_{\varphi}(\omega_{i}) \otimes \left(A_{i}^{(\lambda)}\right)^{-1} \right)^{-1} 
\in 
B\left(\bigoplus_{\lambda \in \Lambda} (\mathcal{K}_{\varphi} \otimes \mathcal{H}_{n_{\lambda}})\right). 
\]
Therefore, under the identification above, it follows that 
\begin{align*}
M_{\varphi}\left(\bigoplus_{\lambda \in \Lambda}A_{1}^{(\lambda)}, \cdots, \bigoplus_{\lambda \in \Lambda}A_{d}^{(\lambda)}\right)
&=\bigoplus_{\lambda \in \Lambda} V_{\xi_{\varphi}, n_{\lambda}}^{\ast}\left(\sum_{i=1}^{d} \pi_{\varphi}(\omega_{i}) \otimes \left(A_{i}^{(\lambda)}\right)^{-1}\right)^{-1}V_{\xi_{\varphi}, n_{\lambda}} \\
&=\bigoplus_{\lambda \in \Lambda}M_{\varphi}(A_{1}^{(\lambda)}, \cdots, A_{d}^{(\lambda)}). 
\end{align*}
Hence, we are done. 
\end{proof}


By Lemmas \ref{finitelevel} and \ref{fromstatetomean}, we have $\varphi_{M_{\varphi}}=\varphi$ for every state $\varphi \in K_{1}$. 
Thus, the correspondence $M \mapsto \varphi_{M}$ is surjective. 
By Lemmas \ref{compression} and \ref{fromstatetomean}, we already have $M=M_{\varphi_{M}}$ holds on $\coprod_{n \in \mathbb{N}}(\mathcal{P}_{n})^{d}$. 
The next lemma establishes the injectivity. 
We will use the same notations as in Lemmas \ref{compression} and \ref{fromstatetomean}. 


\begin{lem}\label{frommeantostate}
For every $M \in \mathfrak{M}_{d}$, $M=M_{\varphi_{M}}$ holds on $\coprod_{1 \leq n \leq \aleph_{0}}(\mathcal{P}_{n})^{d}$. 
\end{lem}

\begin{proof}
Let $M \in \mathfrak{M}_{d}$. 
We have already shown that $M=M_{\varphi_{M}}$ on $\coprod_{n \in \mathbb{N}}(\mathcal{P}_{n})^{d}$. 
It remains to consider the case $n=\aleph_{0}$. 
Fix any $d$-tuple $(A_{1}, \cdots, A_{d}) \in (\mathcal{P}_{\aleph_{0}})^{d}$. 
Since $A_{1}, \cdots, A_{d}$ are bounded, there exists $c>\max_{1 \leq i \leq d}\|A_{i}\|$ such that $A_{i} \leq cI_{\aleph_{0}}$ for all $i=1, \cdots, d$. 
By the separability of $\mathcal{H}_{\aleph_{0}}$, 
there exists a sequence $\{p_{k}\}_{k=1}^{\infty}$ of non-zero finite-rank projections on $\mathcal{H}_{\aleph_{0}}$ such that $p_{k} \nearrow I_{\aleph_{0}}$ 
in the strong operator topology as $k \to \infty$. 
We define a sequence $\{A_{i}^{(k)}\}_{k=1}^{\infty}$ in $B(\mathcal{H}_{\aleph_{0}})$ by 
\[
A_{i}^{(k)}:=cI_{\aleph_{0}}-(cI_{\aleph_{0}}-A_{i})^{1/2}p_{k}(cI_{\aleph_{0}}-A_{i})^{1/2}
\]
for each $i=1, \cdots, d$. 
Since $A_{i}^{(k)}-A_{i}=(cI_{\aleph_{0}}-A_{i})^{1/2}(I_{\aleph_{0}}-p_{k})(cI_{\aleph_{0}}-A_{i})^{1/2}$, 
\[
A_{i}^{(k)} \searrow A_{i}
\]
in the strong operator topology as $k \to \infty$ for each $i=1, \cdots, d$. 
Since $cI_{\aleph_{0}}-A_{i}^{(k)}$ is a finite-rank operator for all $k \in \mathbb{N}$, 
$R_{k}:={\rm span}\left(\bigcup_{i=1}^{d} {\rm ran}\left(cI_{\aleph_{0}}-A_{i}^{(k)}\right)\right)$ is finite dimensional for all $k \in \mathbb{N}$. 
We have 
\[
A_{i}^{(k)}\eta
=\left(cI_{\aleph_{0}}-\left(cI_{\aleph_{0}}-A_{i}^{(k)}\right)\right)\eta
=c\eta-\left(cI_{\aleph_{0}}-A_{i}^{(k)}\right)\eta 
\in R_{k}
\]
for all $\eta \in R_{k}$ and all $k \in \mathbb{N}$. 
Moreover, since  
\[
\left\langle \left(cI_{\aleph_{0}}-A_{i}^{(k)}\right)\zeta, \nu \right\rangle_{\mathcal{H}_{\aleph_{0}}}
=\left\langle \zeta, \left(cI_{\aleph_{0}}-A_{i}^{(k)}\right)\nu \right\rangle_{\mathcal{H}_{\aleph_{0}}}
=0
\]
for any $\zeta \in R_{k}^{\perp}$ and any $\nu \in \mathcal{H}_{\aleph_{0}}$, 
we also have $A_{i}^{(k)}\zeta=c \, \zeta$ for all $\zeta \in R_{k}^{\perp}$ and all $k \in \mathbb{N}$. 
Hence, we obtain a decomposition 
\[
A_{i}^{(k)}=A_{i}^{(k)}|_{R_{k}} \oplus cI_{R_{k}^{\perp}}
\]
with respect to the orthogonal decomposition $\mathcal{H}_{\aleph_{0}}=R_{k} \oplus R_{k}^{\perp}$. 
Thus, it follows that 
\begin{align*}
M\left(A_{1}^{(k)}, \cdots, A_{d}^{(k)}\right)
&=M\left(A_{1}^{(k)}|_{R_{k}} \oplus cI_{R_{k}^{\perp}}, \cdots, A_{d}^{(k)}|_{R_{k}} \oplus cI_{R_{k}^{\perp}}\right) \\
&=M\left(A_{1}^{(k)}|_{R_{k}}, \cdots, A_{d}^{(k)}|_{R_{k}}\right) \oplus M\left(cI_{R_{k}^{\perp}}, \cdots, cI_{R_{k}^{\perp}}\right) \\
&=M_{\varphi_{M}}\left(A_{1}^{(k)}|_{R_{k}}, \cdots, A_{d}^{(k)}|_{R_{k}}\right) \oplus cI_{R_{k}^{\perp}} \\ 
&=M_{\varphi_{M}}\left(A_{1}^{(k)}|_{R_{k}}, \cdots, A_{d}^{(k)}|_{R_{k}}\right) \oplus M_{\varphi_{M}}(cI_{R_{k}^{\perp}}, \cdots, cI_{R_{k}^{\perp}}) \\ 
&=M_{\varphi_{M}}\left(A_{1}^{(k)}|_{R_{k}} \oplus cI_{R_{k}^{\perp}}, \cdots, A_{d}^{(k)}|_{R_{k}} \oplus cI_{R_{k}^{\perp}}\right) \\
&=M_{\varphi_{M}}\left(A_{1}^{(k)}, \cdots, A_{d}^{(k)}\right)
\end{align*}
for all $k \in \mathbb{N}$, by the finite-dimensional case and (M2), (M4), and (M5). 
Letting $k \to \infty$ yields $M\left(A_{1}, \cdots, A_{d}\right)=M_{\varphi_{M}}\left(A_{1}, \cdots, A_{d}\right)$ by (M3). 
\end{proof}



\section{NC Integral Representation of Functions in $\mathfrak{M}_{d}$ (Main Result)}

For each cardinal $1 \leq n \leq \aleph_{0}$, let $K_{n}$ denote the set of all unital completely positive maps from $C_{u}^{\ast}(\mathbb{C}^{d})$ to $B(\mathcal{H}_{n})$. 
Set 
\[
K:=\coprod_{1 \leq n \leq \aleph_{0}} K_{n}, 
\]
that is, $K$ is the nc state space of $C_{u}^{\ast}(\mathbb{C}^{d})$ (Definition $\ref{ncstatespofopsys}$). 
Note that $K_{1}$ is the ordinary state space of $C_{u}^{\ast}(\mathbb{C}^{d})$. 

Here is the main theorem in this paper. 

\begin{thm}\label{mainthm} 
For every $M \in \mathfrak{M}_{d}$, there exists a unique state $\varphi_{M} \in K_{1}$ on $C_{u}^{\ast}(\mathbb{C}^{d})$ such that 
\[
M(A_{1}, \cdots, A_{d})
=
\left(\varphi_{M} \otimes {\rm id}_{B(\mathcal{H}_{n})}\right)\left[\left(\sum_{i=1}^{d} \omega_{i} \otimes A_{i}^{-1}\right)^{-1}\right]
\]
for any cardinal number $1 \leq n \leq \aleph_{0}$ and any $d$-tuple $(A_{1}, \cdots, A_{d}) \in (\mathcal{P}_{n})^{d}$, 
where the inverse is taken in the minimal tensor product $C_{u}^{\ast}(\mathbb{C}^{d}) \otimes_{\min} B(\mathcal{H}_{n})$. 
The correspondence 
\[
\mathfrak{M}_{d} \to K_{1}, \quad M \mapsto \varphi_{M}
\]
is an affine bijection. 

Moreover, there exists an admissible $\mathbb{C}$-valued nc probability measure $\lambda=(\lambda_{m})_{1 \leq m \leq \aleph_{0}}$ on $K$ 
that represents $\varphi_{M}$ and is supported in the nc extreme points $\partial K$ of $K$. 
For every such nc measure $\lambda$, every cardinal $1 \leq n \leq \aleph_{0}$ and every $(A_{1}, \cdots, A_{d}) \in (\mathcal{P}_{n})^{d}$, we have 
\begin{equation}\label{ncintexp}
M(A_{1}, \cdots, A_{d})
=
\sum_{1 \leq m \leq \aleph_{0}} \int_{(\partial K)_{m}} \left(\sum_{i=1}^{d} x(\omega_{i}) \otimes A_{i}^{-1}\right)^{-1} d\lambda_{m}^{(n)} (x),
\end{equation}
where $\lambda_{m}^{(n)}(E):=\lambda_{m}(E) \, \overline{\otimes} \, {\rm id}_{B(\mathcal{H}_{n})}$ for any Borel set $E \subset K_{m}$. 
\end{thm}

\begin{rem}\label{algtensorsptensor}
The inverse in $\eqref{ncintexp}$ is taken in the minimal tensor product $B(\mathcal{H}_{m}) \otimes_{\min} B(\mathcal{H}_{n})$. 
However, under the canonical inclusion and identification 
\[
B(\mathcal{H}_{m}) \otimes_{\min} B(\mathcal{H}_{n}) \subset B(\mathcal{H}_{m}) \, \overline{\otimes} \, B(\mathcal{H}_{n}) \simeq B(\mathcal{H}_{m} \otimes \mathcal{H}_{n}),   
\]
we will regard the integrand at each level $m$ as a $B(\mathcal{H}_{m} \otimes \mathcal{H}_{n})$-valued function 
in order to apply the noncommutative integration theory reviewed in Sections 3.3 and 3.4, 
where $\overline{\otimes}$ denotes the spatial tensor product of von Neumann algebras. 
For normal completely bounded maps $\Phi$ and $\Psi$ between von Neumann algebras, 
we also write $\Phi \overline{\otimes} \Psi$ for the unique normal extension of their algebraic tensor product to the spatial tensor product of the von Neumann algebras. 
Moreover, we understand Fubini maps $($or slice maps$)$ on minimal tensor products and spatial tensor products as the unique norm-continuous and normal extensions, 
respectively, of the corresponding Fubini maps on algebraic tensor products. 
\end{rem}

\begin{proof}[Proof of Theorem $\ref{mainthm}$] 
As seen in Section 4, the correspondence $\mathfrak{M}_{d} \to K_{1}, M \mapsto \varphi_{M}$ is well defined and injective by Lemmas $\ref{compression}$, $\ref{finitelevel}$ and $\ref{frommeantostate}$. 
Lemma $\ref{fromstatetomean}$ shows that the correspondence is surjective. 
A direct computation shows that 
\[
\varphi_{tM_{1}+(1-t)M_{2}}=t\varphi_{M_{1}}+(1-t)\varphi_{M_{2}}
\]
for all $M_{1}, M_{2} \in \mathfrak{M}_{d}$ and all $t \in [0, 1]$, that is, the correspondence is affine. 

We will prove the integral representation $\eqref{ncintexp}$.  
Since $C_{u}^{\ast}(\mathbb{C}^{d})$ is generated by finitely many elements, it is separable. 
By Theorem $\ref{catedual}$, $C_{u}^{\ast}(\mathbb{C}^{d})$ is completely order isomorphic to $A(K)$, 
where we regard $C_{u}^{\ast}(\mathbb{C}^{d})$ as an operator system. 
Therefore $A(K)$ is also separable.  
Then, by Theorem $\ref{ncintrepn}$, 
there exists an admissible nc probability measure $\lambda=(\lambda_{m})_{1 \leq m \leq \aleph_{0}}$ on $K$ 
that represents the state $\varphi_{M}$ and is supported in the nc extreme points $\partial K$. 
Fix a cardinal number $1 \leq n \leq \aleph_{0}$, a $d$-tuple $(A_{1}, \cdots, A_{d}) \in (\mathcal{P}_{n})^{d}$ and $\xi ,\eta \in \mathcal{H}_{n}$. 
Let $\phi_{\xi, \eta}$ be the linear functional on $B(\mathcal{H}_{n})$ defined by 
\[
\phi_{\xi, \eta}(T):=\langle T\xi, \eta \rangle_{\mathcal{H}_{n}}.  
\]
We define a continuous nc affine function $a_{\xi, \eta} \in A(K)$ by 
\[
a_{\xi, \eta}(x):=x\left[\left({\rm id}_{C_{u}^{\ast}(\mathbb{C}^{d})} \otimes \phi_{\xi, \eta}\right)\left(\left(\sum_{i=1}^{d} \omega_{i} \otimes A_{i}^{-1}\right)^{-1}\right)\right].
\]
Since $\lambda$ represents $\varphi_{M}$,  
$b(\varphi_{M})=\sum_{1 \leq m \leq \aleph_{0}} \int_{(\partial K)_{m}} b(x)\,d\lambda_{m}(x)$ holds for any $b \in A(K)$. 
In particular, 
\begin{equation}\label{varphiM}
\varphi_{M}\left[\left({\rm id}_{C_{u}^{\ast}(\mathbb{C}^{d})} \otimes \phi_{\xi, \eta}\right)\left(\left(\sum_{i=1}^{d} \omega_{i} \otimes A_{i}^{-1}\right)^{-1}\right)\right]
=
\sum_{1 \leq m \leq \aleph_{0}} \int_{(\partial K)_{m}} a_{\xi, \eta}(x)\,d\lambda_{m}(x)
\end{equation}
holds, and the left-hand side of $\eqref{varphiM}$ is 
\begin{align*}
\varphi_{M}\left[\left({\rm id}_{C_{u}^{\ast}(\mathbb{C}^{d})} \otimes \phi_{\xi, \eta}\right)\left(\left(\sum_{i=1}^{d} \omega_{i} \otimes A_{i}^{-1}\right)^{-1}\right)\right]
&=\left(\varphi_{M} \otimes \phi_{\xi, \eta}\right)\left(\left(\sum_{i=1}^{d} \omega_{i} \otimes A_{i}^{-1}\right)^{-1}\right) \\
&=\phi_{\xi, \eta}\left[\left(\varphi_{M} \otimes {\rm id}_{B(\mathcal{H}_{n})}\right)\left(\left(\sum_{i=1}^{d} \omega_{i} \otimes A_{i}^{-1}\right)^{-1}\right)\right] \\
&=\phi_{\xi, \eta}\left[M(A_{1}, \cdots, A_{d})\right] \\
&=\langle M(A_{1}, \cdots, A_{d})\xi, \eta \rangle_{\mathcal{H}_{n}}. 
\end{align*}
On the other hand, using the canonical inclusion in Remark $\ref{algtensorsptensor}$, 
we can write the integrand in $\eqref{varphiM}$ for $x \in (\partial K)_{m}$ as follows. 
\begin{align*}
a_{\xi, \eta}(x)
&=\left({\rm id}_{B(\mathcal{H}_{m})} \, \overline{\otimes} \, \phi_{\xi, \eta}\right)\left[(x \otimes {\rm id}_{B(\mathcal{H}_{n})})\left(\left(\sum_{i=1}^{d} \omega_{i} \otimes A_{i}^{-1}\right)^{-1}\right)\right] \\
&=\left({\rm id}_{B(\mathcal{H}_{m})} \, \overline{\otimes} \, \phi_{\xi, \eta}\right)\left[\left(\sum_{i=1}^{d} x(\omega_{i}) \otimes A_{i}^{-1}\right)^{-1}\right]. 
\end{align*}
Note that each $x \in (\partial K)_{m}$ is an $m$-dimensional unital irreducible representation, and hence, $x \otimes {\rm id}_{B(\mathcal{H}_{n})}$ preserves inverses. 
By the discussion above, $\eqref{varphiM}$ is equivalent to 
\begin{equation}\label{generalintexp}
\langle M(A_{1}, \cdots, A_{d})\xi, \eta \rangle_{\mathcal{H}_{n}}
=
\sum_{1 \leq m \leq \aleph_{0}} \int_{(\partial K)_{m}} 
\left({\rm id}_{B(\mathcal{H}_{m})} \, \overline{\otimes} \, \phi_{\xi, \eta}\right)\left[\left(\sum_{i=1}^{d} x(\omega_{i}) \otimes A_{i}^{-1}\right)^{-1}\right] d\lambda_{m}(x), 
\end{equation}
and this identity holds even if the cardinal $n$ is $\aleph_{0}$. 

To deduce $\eqref{ncintexp}$ from $\eqref{generalintexp}$, 
fix $1 \leq m \leq \aleph_{0}$ and we define $F_{m} : (\partial K)_{m} \to B(\mathcal{H}_{m} \otimes \mathcal{H}_{n})$ by 
\[
F_{m}(x)=\left(\sum_{i=1}^{d} x(\omega_{i}) \otimes A_{i}^{-1}\right)^{-1}. 
\]
Firstly, we will show that $F_{m}$ is weak$^{\ast}$ continuous. 
Suppose that a net $\{x_{\lambda}\}_{\lambda \in \Lambda}$ in $(\partial K)_{m}$ converges to $x \in (\partial K)_{m}$. 
A direct computation shows that 
\[
\langle (S_{1} \otimes S_{2})(u \otimes \xi), v \otimes \eta \rangle_{\mathcal{H}_{m} \otimes \mathcal{H}_{n}}
=\langle [({\rm id}_{B(\mathcal{H}_{m})} \, \overline{\otimes} \, \phi_{\xi, \eta})(S_{1} \otimes S_{2})]u, v \rangle_{\mathcal{H}_{m}}
\] 
for all $S_{1} \in B(\mathcal{H}_{m})$, $S_{2} \in B(\mathcal{H}_{n})$, $u, v \in \mathcal{H}_{m}$ and $\xi, \eta \in \mathcal{H}_{n}$. 
By linearity and weak$^{\ast}$ continuity, this identity extends from elementary tensors to any elements of $B(\mathcal{H}_{m} \otimes \mathcal{H}_{n})$. 
Applying it to $F_{m}(x)$ and using $a_{\xi, \eta}(x)=\left({\rm id}_{B(\mathcal{H}_{m})} \, \overline{\otimes} \, \phi_{\xi, \eta}\right)\left[F_{m}(x)\right]$, we obtain 
\[
\langle F_{m}(x)(u \otimes \xi), v \otimes \eta \rangle_{\mathcal{H}_{m} \otimes \mathcal{H}_{n}}=\langle a_{\xi, \eta}(x)u, v \rangle_{\mathcal{H}_{m}}. 
\]
Note that $a_{\xi, \eta}$ is a continuous nc affine function. 
Let $c:=\max_{1 \leq i \leq d}\|A_{i}\|$. 
Then we have $0 \leq F_{m}(x) \leq c(I_{m} \otimes I_{n})$ for every $x \in (\partial K)_{m}$. 
Since $F_{m}$ is uniformly bounded and the linear span of elementary tensors is dense in $\mathcal{H}_{m} \otimes \mathcal{H}_{n}$,
we have, for all $\zeta, \theta \in \mathcal{H}_{m} \otimes \mathcal{H}_{n}$, 
\[
\langle F_{m}(x_{\lambda})\zeta, \theta \rangle_{\mathcal{H}_{m} \otimes \mathcal{H}_{n}} \to \langle F_{m}(x)\zeta, \theta \rangle_{\mathcal{H}_{m} \otimes \mathcal{H}_{n}}. 
\]
Thus $F_{m}$ is weak$^{\ast}$ continuous since the weak operator and weak$^{\ast}$ topologies coincide on norm-bounded sets. Hence 
$F_{m}^{-1}(E) \in {\rm Bor}((\partial K)_{m})$ for any weak$^{\ast}$ Borel subset $E \subset B(\mathcal{H}_{m} \otimes \mathcal{H}_{n})$. 
Moreover, since $\mathcal{H}_{m} \otimes \mathcal{H}_{n}$ is separable, the closed ball of radius $c$ centered at zero, which contains the range of $F_{m}$, is weak$^{\ast}$ compact and metrizable. 
This implies that $F_{m}$ is measurable. 

For each $E \in {\rm Bor}(K_{m})$, let $\lambda_{m}^{(n)}(E):=\lambda_{m}(E) \, \overline{\otimes} \, {\rm id}_{B(\mathcal{H}_{n})}$.
We show that $\lambda_{m}^{(n)}$ is countably additive and absolutely continuous. 
Fix $\rho \in B(\mathcal{H}_{n})_{\ast}$. 
For all $E \in {\rm Bor}(K_{m})$, $S_{1} \in B(\mathcal{H}_{m})$ and $S_{2} \in B(\mathcal{H}_{n})$, we have 
\begin{align*}
\rho\left(\lambda_{m}^{(n)}(E)(S_{1} \otimes S_{2})\right)
&=\rho\left(\left(\lambda_{m}(E) \, \overline{\otimes} \, {\rm id}_{B(\mathcal{H}_{n})}\right)(S_{1} \otimes S_{2})\right) \\
&=\rho\left(\left(\lambda_{m}(E)(S_{1})\right) \otimes S_{2} \right) \\
&=\lambda_{m}(E)\left(\left({\rm id}_{B(\mathcal{H}_{m})} \, \overline{\otimes} \, \rho \right)(S_{1} \otimes S_{2})\right), 
\end{align*}
and hence, it follows that 
\begin{equation}\label{rholambdaamp}
\rho\left(\lambda_{m}^{(n)}(E)(T)\right)=\lambda_{m}(E)\left(\left({\rm id}_{B(\mathcal{H}_{m})} \, \overline{\otimes} \, \rho \right)(T)\right)
\end{equation}
for every $E \in {\rm Bor}(K_{m})$ and every $T \in B(\mathcal{H}_{m} \otimes \mathcal{H}_{n})$ 
since the algebraic tensor product of $B(\mathcal{H}_{m})$ and $B(\mathcal{H}_{n})$ is weak$^{\ast}$ dense in $B(\mathcal{H}_{m} \otimes \mathcal{H}_{n})$. 
Therefore, for any countable family $\{E_{j}\}_{j=1}^{\infty}$ of pairwise disjoint Borel subsets of $K_{m}$ and any $T \in B(\mathcal{H}_{m} \otimes \mathcal{H}_{n})$,  
\begin{align*}
\rho\left(\lambda_{m}^{(n)}\left(\bigcup_{j=1}^{\infty} E_{j}\right)(T)\right)
&=\lambda_{m}\left(\bigcup_{j=1}^{\infty} E_{j}\right)\left(\left({\rm id}_{B(\mathcal{H}_{m})} \, \overline{\otimes} \, \rho \right)(T)\right) \\
&=\sum_{j=1}^{\infty} \lambda_{m}\left(E_{j}\right)\left(\left({\rm id}_{B(\mathcal{H}_{m})} \, \overline{\otimes} \, \rho \right)(T)\right) \\
&=\sum_{j=1}^{\infty} \rho\left(\lambda_{m}^{(n)}\left(E_{j}\right)(T)\right), 
\end{align*}
that is, $\lambda_{m}^{(n)}$ is countably additive. 
Moreover, each $\lambda_{m}$ is absolutely continuous with respect to some scalar-valued measure $\nu_{m}$ since $\lambda$ is admissible, 
and thus, $\lambda_{m}^{(n)}$ is also absolutely continuous. 

Taking $\rho=\phi_{\xi, \eta}$ in $\eqref{rholambdaamp}$, we obtain 
\[
\phi_{\xi, \eta}\left(\lambda_{m}^{(n)}(E)(T)\right)
=
\lambda_{m}(E)\left(\left({\rm id}_{B(\mathcal{H}_{m})} \, \overline{\otimes} \, \phi_{\xi, \eta}\right)(T)\right)
\] 
for all $E \in {\rm Bor}(K_{m})$,  $T \in B(\mathcal{H}_{m} \otimes \mathcal{H}_{n})$ and $\xi, \eta \in \mathcal{H}_{n}$. 
Thus, for every bounded simple function $f=\sum_{k=1}^{\infty}\chi_{E_{k}}T_{k}$ and all $\xi, \eta \in \mathcal{H}_{n}$, it follows that 
\begin{equation}\label{innerprodandsimplefnc}
\begin{aligned}
\left\langle \left(\int_{(\partial K)_{m}} f(x) \, d\lambda_{m}^{(n)}(x)\right)\xi, \eta\right\rangle_{\mathcal{H}_{n}}
&=\sum_{k=1}^{\infty} \phi_{\xi, \eta}\left(\lambda_{m}^{(n)}(E_{k})(T_{k})\right) \\
&=\sum_{k=1}^{\infty} \lambda_{m}(E_{k})\left(\left({\rm id}_{B(\mathcal{H}_{m})} \, \overline{\otimes} \, \phi_{\xi, \eta}\right)(T_{k})\right) \\
&=\int_{(\partial K)_{m}} \left({\rm id}_{B(\mathcal{H}_{m})} \, \overline{\otimes} \, \phi_{\xi, \eta}\right) \left(f(x)\right) \, d\lambda_{m}(x)
\end{aligned}
\end{equation}
by Definition $\ref{intforsimfunc}$.  
By Lemma $\ref{FujimotoLem33}$, 
every bounded measurable function can be approximated by uniformly norm-bounded simple functions with respect to the weak$^{\ast}$-uniform convergence topology. 
Since ${\rm id}_{B(\mathcal{H}_{m})} \, \overline{\otimes} \, \phi_{\xi, \eta}$ is normal, it preserves this convergence.  
Hence, by the continuity of the integration maps on norm-bounded subsets, 
\[
\left\langle \left(\int_{(\partial K)_{m}} f(x) \, d\lambda_{m}^{(n)}(x)\right)\xi, \eta\right\rangle_{\mathcal{H}_{n}}
=
\int_{(\partial K)_{m}} \left({\rm id}_{B(\mathcal{H}_{m})} \, \overline{\otimes} \, \phi_{\xi, \eta}\right) \left(f(x)\right) \, d\lambda_{m}(x) 
\]
holds 
for every bounded measurable function $f$. 
Since $0 \leq F_{m}(x) \leq c(I_{m} \otimes I_{n})$ for every $x \in (\partial K)_{m}$, we obtain 
\[
0 
\leq \int_{(\partial K)_{m}} F_{m}(x) \, d\lambda_{m}^{(n)}(x) 
\leq c \int_{(\partial K)_{m}} (I_{m} \otimes I_{n}) \, d\lambda_{m}^{(n)}(x)
=c \left(\lambda_{m}((\partial K)_{m})\left(I_{m}\right) \otimes I_{n}\right). 
\]
This yields 
\[
\left\|\int_{(\partial K)_{m}} F_{m}(x) \, d\lambda_{m}^{(n)}(x)\right\| 
\leq c \, \lambda_{m}((\partial K)_{m})\left(I_{m}\right) 
\leq c \, \lambda_{m}(K_{m})\left(I_{m}\right). 
\]
Since $\lambda$ is an nc probability measure, we obtain 
\[
\sum_{1 \leq m \leq \aleph_{0}} \left\|\int_{(\partial K)_{m}} F_{m}(x)\,d\lambda_{m}^{(n)}(x)\right\| 
\leq c \sum_{1 \leq m \leq \aleph_{0}} \lambda_{m}(K_{m})\left(I_{m}\right) 
=c, 
\]
and hence, the series $\sum_{1 \leq m \leq \aleph_{0}} \int_{(\partial K)_{m}} F_{m}(x)\,d\lambda_{m}^{(n)}(x)$ converges absolutely in the norm topology. 
Thus, for all $\xi, \eta \in \mathcal{H}_{n}$, it follows that 
\begin{align*}
\left\langle \left(\sum_{1 \leq m \leq \aleph_{0}} \int_{(\partial K)_{m}} F_{m}(x)\,d\lambda_{m}^{(n)}(x)\right)\xi, \eta\right\rangle_{\mathcal{H}_{n}}
&=\sum_{1 \leq m \leq \aleph_{0}} \int_{(\partial K)_{m}} \left({\rm id}_{B(\mathcal{H}_{m})} \, \overline{\otimes} \, \phi_{\xi, \eta}\right)(F_{m}(x)) \, d\lambda_{m}(x) \\
&=\langle M(A_{1}, \cdots, A_{d})\xi, \eta \rangle_{\mathcal{H}_{n}}
\end{align*}
by $\eqref{generalintexp}$ and $\eqref{innerprodandsimplefnc}$. 
Then, we obtain the desired integral representation 
\[
M(A_{1}, \cdots, A_{d})
=
\sum_{1 \leq m \leq \aleph_{0}} \int_{(\partial K)_{m}} F_{m}(x)\,d\lambda_{m}^{(n)}(x).
\]
Therefore, we are done. 
\end{proof}

For the sake of simplicity, we will write 
\[
\int_{\partial K} \left(\sum_{i=1}^{d} x(\omega_{i}) \otimes A_{i}^{-1}\right)^{-1} d\lambda^{(n)}(x)
\]
for the integral on the right-hand side of $\eqref{ncintexp}$. 

\begin{cnvt}
By a slight abuse of terminology, 
we say that an admissible $\mathbb{C}$-valued nc probability measure $\lambda$ on $K$ supported in $\partial K$ represents $M \in \mathfrak{M}_{d}$ 
if it represents the corresponding state $\varphi_{M}$ in the sense of Definition $\ref{lambdarepresent}$. 
\end{cnvt}

\begin{rem}\label{remarkonhm}
For a unital $m$-dimensional $\ast$-representation $x$ of $C_{u}^{\ast}(\mathbb{C}^{d})$, we have 
\[
\sum_{i=1}^{d} x(\omega_{i})=x\left(\sum_{i=1}^{d} \omega_{i}\right)=I_{m}
\] 
since $\sum_{i=1}^{d} \omega_{i}=1_{C_{u}^{\ast}(\mathbb{C}^{d})}$. 
Therefore, 
the integrand in $\eqref{ncintexp}$ can be regarded as a harmonic mean of $I_{m} \otimes A_ {1}, \cdots, I_{m} \otimes A_{d}$ 
with operator-valued weights $x(\omega_{1}) \otimes I_{n}, \cdots, x(\omega_{d}) \otimes I_{n}$. 
\end{rem}


\section{Relation between Theorem \ref{mainthm} and Kubo-Ando's Integral Representation}

We first recall the special case of the Kubo--Ando integral representation theorem \cite[Theorem 3.4]{And80} for operator means.   

\begin{thm}[{\cite[Theorem 3.4]{And80}}]
For every operator mean $\sigma$, there exists a unique positive finite Borel measure $\mu$ on $[0, \infty]$ such that 
\begin{equation}\label{kuboandointexp}
A \sigma B=\mu\left(\{0\}\right)A+\mu\left(\{\infty\}\right)B+\int_{(0, \infty)} \frac{1+s}{s}\left((sA) : B\right) \, d\mu(s) 
\end{equation}
for all bounded positive operators $A, B$ on a Hilbert space.  
\end{thm}
By this theorem, it is easy to see that there exists a positive Borel probability measure $\nu$ on $[0, 1]$ such that 
\[
A \sigma B=\int_{[0, 1]} A !_{t} B \, d\nu(t), 
\]
where $A !_{t} B$ denotes the $t$-weighted harmonic mean of $A$ and $B$, defined by 
\[
A !_{t} B:=\left((1-t)A^{-1}+tB^{-1}\right)^{-1}
\]
for bounded invertible positive operators. 

Recall that, in the introduction, we interpreted the weights in Kubo--Ando integral representation in terms of the irreducible representations of $C([0, 1])$. 
This observation is our starting point and guided us in extending the integral representation to the multivariate setting. 
In this section, we will proceed in the opposite direction, that is, we will show that the Kubo--Ando integral representation for bounded invertible positive operators 
is a special case of Theorem \ref{mainthm}.  
For further details on operator and matrix means, see \cite{Bha07}, \cite{And80}, and \cite{Hia14}. 

Consider the case $d=2$ of Theorem $\ref{mainthm}$. 
Let us recall the notation. 
Let $e_{1}, e_{2}$ denote the standard basis of $\mathbb{C}^{2}$, namely, $e_{1}=[1, 0], e_{2}=[0, 1]$, 
and let $\kappa : \mathbb{C}^{2} \to C_{u}^{\ast}(\mathbb{C}^{2})$ denote the canonical unital completely isometric embedding. 
We write $\omega_{1}$ and $\omega_{2}$ for $\kappa(e_{1})$ and $\kappa(e_{2})$, respectively.  

We first explain that $C([0, 1])$ arises naturally in the case $d=2$.  
By definition, we have $C_{u}^{\ast}(\mathbb{C}^{2})=C^{\ast}(1_{C_{u}^{\ast}(\mathbb{C}^{2})}, \omega_{1}, \omega_{2})$. 
However, since $\kappa$ is the canonical unital completely isometric embedding, we have 
\[
\omega_{1}, \omega_{2} \geq 0 \quad \text{and} \quad \omega_{1}=1_{C_{u}^{\ast}(\mathbb{C}^{2})}-\omega_{2}, 
\]
and hence, $C_{u}^{\ast}(\mathbb{C}^{2})=C^{\ast}(1_{C_{u}^{\ast}(\mathbb{C}^{2})}, \omega_{2})$. 
Since $\omega_{2}$ is self-adjoint, the continuous functional calculus 
identifies $\omega_{1}$ and $\omega_{2}$ with $1-t$ and $t$, respectively. 
This gives an isometric $\ast$-isomorphism $C_{u}^{\ast}(\mathbb{C}^{2}) \simeq C(\sigma(\omega_{2}))$, 
where $\sigma(\omega_{2})$ denotes the spectrum of $\omega_{2}$ and $C(\sigma(\omega_{2}))$ is the set of all continuous functions on $\sigma(\omega_{2})$. 
It is easy to see that $\sigma(\omega_{2}) \subset [0, 1]$. 
Conversely, it is also immediate that $[0, 1] \subset \sigma(\omega_{2})$ by the universal property of $C_{u}^{\ast}(\mathbb{C}^{2})$. 
Thus we obtain an isometric $\ast$-isomorphism $C_{u}^{\ast}(\mathbb{C}^{2}) \simeq C([0, 1])$. 

Let $K$ denote the nc state space of $C([0, 1])$. 
It is known that the nc extreme points of the nc state space of a unital $C^{\ast}$-algebra are its irreducible representations (see \cite[Example 16.7.10]{Dav25} or \cite[Example 6.1.8]{DK25}).  
Since $C([0, 1])$ is a commutative $C^{\ast}$-algebra, its irreducible representations are precisely the evaluation maps at each $t \in [0, 1]$ given by 
\[
x_{t} : C([0, 1]) \to \mathbb{C}, \ x_{t}(f)=f(t), 
\]
and hence, $\partial K=\{x_{t} : t \in [0, 1]\} \subset K_{1}$. 

Let $\sigma$ be a Kubo-Ando operator mean. 
We define $M_{\sigma} \in \mathfrak{M}_{2}$ by $M_{\sigma}(A, B)=A \sigma B$ for any $A, B \in \mathcal{P}_{n}$ and any $1 \leq n \leq \aleph_{0}$. 
Since the continuous functional calculus preserves direct sums, $M_{\sigma}$ satisfies (M5). 
By Theorem $\ref{mainthm}$, 
there exists an admissible nc probability measure $\lambda=(\lambda_{m})_{1 \leq m \leq \aleph_{0}}$ that represents $M_{\sigma}$ and is supported in $\partial K$. 
By the discussion above, only the first component $\lambda_{1}$ of $\lambda$ contributes to the nc integral representation. 

Since the map $t \mapsto x_{t}$ is a homeomorphism from $[0, 1]$ onto $(\partial K)_{1}$, 
the map $\nu : {\rm Bor}([0, 1]) \to \mathbb{C}$ defined by $\nu(E):=\lambda_{1}(\{x_{t} : t \in E\})(1)$ is a scalar-valued Borel probability measure. 
Identifying $\mathbb{C} \otimes B(\mathcal{H}_{n})$ with $B(\mathcal{H}_{n})$, we obtain 
\begin{equation}\label{MABint} 
\begin{aligned}
M_{\sigma}(A, B)
&=\int_{(\partial K)_{1}} \left(x_{t}(\omega_{1}) \otimes A^{-1}+x_{t}(\omega_{2}) \otimes B^{-1}\right)^{-1} d\lambda_{1}^{(n)} (\hat{t}) \\
&=\int_{[0, 1]} \left((1-t)A^{-1}+tB^{-1}\right)^{-1} \, d\nu(t). 
\end{aligned}
\end{equation}
We define a homeomorphism $g : [0, 1] \to [0, \infty]$ by $g(t):=t(1-t)^{-1}$ for every $t \in [0, 1)$ and $g(1):=\infty$. 
Let $\mu$ be the push-forward measure of $\nu$ under $g$, i.e., 
\[
\mu(E):=\nu\left(g^{-1}(E)\right)
\]
for any $E \in {\rm Bor}([0, \infty])$. 
Then the change of variables $s=g(t)$ for $t \in (0, 1)$ yields 
\[
\left((1-t)A^{-1}+tB^{-1}\right)^{-1}
=\left(\frac{1}{1+s}A^{-1}+\frac{s}{1+s}B^{-1}\right)^{-1}
=\frac{1+s}{s}\left((sA) : B\right), 
\]
where $(sA) : B$ denotes the parallel sum of $sA$ and $B$ \cite{And80}. Substituting into $\eqref{MABint}$, we obtain 
\begin{equation}\label{AsigmaBint}
\begin{aligned}
A \sigma B
&=M_{\sigma}(A, B) \\
&=\int_{[0, 1]} \left((1-t)A^{-1}+tB^{-1}\right)^{-1} \, d\nu(t) \\
&=\mu\left(\{0\}\right)A+\mu\left(\{\infty\}\right)B+\int_{(0, \infty)} \frac{1+s}{s}\left((sA) : B\right) \, d\mu(s).
\end{aligned}
\end{equation}

We will show the uniqueness of the finite positive Borel measure that represents $\sigma$. 
Suppose that another finite positive Borel measure $\mu^{\prime}$ on $[0, \infty]$ gives the same representation as $\mu$ in $\eqref{AsigmaBint}$. 
Recall that $\lambda$ represents $\varphi_{M_{\sigma}}$, i.e., 
\[
\varphi_{M_{\sigma}}(f)=\int_{[0, 1]} f \, d\nu
\]
for any $f \in C([0, 1])$. 
Let $\nu^{\prime}$ be the push-forward of $\mu^{\prime}$ under $g^{-1}$. Taking $A=B=I$ in $\eqref{AsigmaBint}$ shows that $\mu^{\prime}$ has total mass one. 
Thus $\nu^{\prime}$ defines a state $\varphi_{\nu^{\prime}}$ on $C([0, 1])$ by 
\[
\varphi_{\nu^{\prime}}(f)=\int_{[0, 1]} f \, d\nu^{\prime}
\]
for all $f \in C([0, 1])$. 
Then $M_{\varphi_{\nu^{\prime}}} \in \mathfrak{M}_{2}$ by Lemma $\ref{fromstatetomean}$. 
Moreover, reversing the change of variables above, we obtain 
\[
M_{\varphi_{\nu^{\prime}}}(A, B)
=\int_{[0, 1]} ((1-t)A^{-1}+tB^{-1})^{-1} \, d\nu^{\prime}(t)
=M_{\sigma}(A, B)
\]
for every $1 \leq n \leq \aleph_{0}$ and any $A, B \in \mathcal{P}_{n}$. 
Hence, we have $\varphi_{\nu^{\prime}}=\varphi_{M_{\sigma}}$ by Theorem $\ref{mainthm}$. 
The Riesz--Markov--Kakutani theorem \cite[Theorem 2.14]{Rud87} gives $\nu^{\prime}=\nu$. 
Pushing both measures forward under $g$ yields $\mu^{\prime}=\mu$. 

Finally, we will show that Kubo and Ando's theorem for bounded invertible positive operators on a non-separable Hilbert space follows from Theorem $\ref{mainthm}$. 
Substituting $n=1$, $A=1$ and $B=r \in (0, \infty)$ into $\eqref{MABint}$, we obtain 
\[
f(r):=M_{\sigma}(1, r)=\int_{[0, 1]} ((1-t) \cdot 1+tr^{-1})^{-1} \, d\nu(t). 
\]
Let $A, B$ be bounded invertible positive operators on a non-separable Hilbert space. 
By applying the continuous functional calculus to $A^{-1/2}BA^{-1/2}$, it follows that 
\[
A \sigma B=\int_{[0, 1]} \left((1-t)A^{-1}+tB^{-1}\right)^{-1} \, d\nu(t). 
\] 

Thus, we conclude that Theorem $\ref{mainthm}$ contains the Kubo--Ando's integral representation for bounded invertible positive operators as a special case. 

\begin{rem}
As shown above, when $d=2$, we have $C_{u}^{\ast}(\mathbb{C}^{2}) \simeq C([0, 1])$. 
Hence, the weights associated with each $x \in \partial K$ are scalars. 
On the other hand, if $d \geq 3$, the generators of $C_{u}^{\ast}(\mathbb{C}^{d})$ do not commute. 
Thus, for $d \geq 3$, the weights $x(\omega_{1}), \cdots, x(\omega_{d})$ need not be scalars. 
This is a significant difference between the cases $d=2$ and $d \geq 3$. 

Kirchberg and Wassermann \cite{KW98} studied the universal $C^{\ast}$-algebras of low-dimensional operator systems in a different context.  
Following their argument in \cite[Section 5]{KW98}, we choose two positive contractions $h, k$ generating $M_{2}(\mathbb{C})$ and set 
\[
W_{1}=\frac{h}{2}, \ W_{2}=\frac{k}{2}, \ W_{3}=I_{2}-\frac{h+k}{2}. 
\]
By the universal property of $C_{u}^{\ast}(\mathbb{C}^{3})$, 
the correspondence $\omega_{i} \mapsto W_{i}$ for $i=1, 2, 3$ can be extended to a surjective $\ast$-homomorphism $\pi : C_{u}^{\ast}(\mathbb{C}^{3}) \to M_{2}(\mathbb{C})$. 
By pulling back the states on $M_{2}(\mathbb{C})$ along $\pi$, 
the state space of $M_{2}(\mathbb{C})$ is identified with a face of the state space on $C_{u}^{\ast}(\mathbb{C}^{3})$. 
Thus, by Theorem \ref{mainthm}, $\mathfrak{M}_{3}$ contains a face affinely isomorphic to the state space of $M_{2}(\mathbb{C})$. 
On the other hand, $\mathfrak{M}_{2}$ is affinely isomorphic to the space of Borel probability measures on $[0, 1]$. 
Recall that the normalized trace on $M_{2}(\mathbb{C})$ admits several decompositions into convex combinations of pure states. 
Since every extreme point of a face of a convex set is also an extreme point of the convex set, 
even finite decomposition into convex combinations of extreme points need not be unique in $\mathfrak{M}_{3}$.  
This lack of uniqueness is a source of the difficulty in the case of three variables. 
\end{rem}


\section{Characterization of the Karcher Mean}

In this section, we will apply the result obtained above to the Karcher mean. 
We begin by recalling the definition of the Karcher mean.  
Fix a probability vector $w=[w_{1} \, \cdots \, w_{d}] \in \mathbb{R}^{d}$ with $w_{1}, \cdots, w_{d}>0$ and $\sum_{i=1}^{d}w_{i}=1$. 
The $w$-{\it weighted Karcher mean} $\Lambda_{w}(A_{1}, \cdots, A_{d})$ \cite{Bha06, Moa05} of bounded invertible positive operators $A_{1}, \cdots, A_{d} \in \mathcal{P}_{n}$  
is defined as the unique invertible positive solution $X$ of 
\begin{equation}\label{karchereq}
\sum_{i=1}^{d} w_{i}\log{(X^{-1/2}A_{i}X^{-1/2})}=0.
\end{equation}

We first give an elementary characterization of nc probability measures that represent the weighted Karcher mean. 
As in Section 5, we denote by $K=\coprod_{1 \leq n \leq \aleph_{0}} K_{n}$ the nc state space of $C_{u}^{\ast}(\mathbb{C}^{d})$.
Let $\mathscr{M}_{\rm ad}(\partial K, \Lambda_{w})$ denote the set of all $\mathbb{C}$-valued admissible nc probability measures that represent the $w$-weighted Karcher mean in $d$ variables 
and are supported in the nc extreme points $\partial K$ of $K$. 
Theorem $\ref{mainthm}$ guarantees that $\mathscr{M}_{\rm ad}(\partial K, \Lambda_{w}) \neq \emptyset$. 

\begin{prop}\label{ncmeaswrtKarcherm}
Let $\lambda=(\lambda_{m})_{1 \leq m \leq \aleph_{0}}$ be a $\mathbb{C}$-valued admissible nc probability measure on $K$ that is supported in the nc extreme points $\partial K$. 
The following conditions are equivalent: 
  \begin{enumerate} 
    \item[({\rm i})] $\lambda \in \mathscr{M}_{\rm ad}(\partial K, \Lambda_{w})$. 
    \item[({\rm ii})] For every $1 \leq n \leq \aleph_{0}$ and every $d$-tuple $(H_{1}, \cdots, H_{d}) \in (B(\mathcal{H}_{n})_{\rm sa})^{d}$ with $\sum_{i=1}^{d}w_{i}H_{i}=0$,  
    \[
    \int_{\partial K} \left(\sum_{i=1}^{d} x(\omega_{i}) \otimes e^{-H_{i}}\right)^{-1} d\lambda^{(n)} (x)=I_{n}. 
    \]
  \end{enumerate}
\end{prop}

\begin{proof}
(({\rm i}) $\Longrightarrow$ ({\rm ii})) \ 
Fix $1 \leq n \leq \aleph_{0}$ and a $d$-tuple $(H_{1}, \cdots, H_{d}) \in (B(\mathcal{H}_{n})_{\rm sa})^{d}$ with $\sum_{i=1}^{d}w_{i}H_{i}=0$. 
Consider a $d$-tuple $(e^{H_{1}}, \cdots, e^{H_{d}}) \in (\mathcal{P}_{n})^{d}$. 
Then, we have $\sum_{i=1}^{d}w_{i}\log{(I_{n}^{-1/2}e^{H_{i}}I_{n}^{-1/2})}=\sum_{i=1}^{d}w_{i}H_{i}=0$, i.e., 
$\Lambda_{w}(e^{H_{1}}, \cdots, e^{H_{d}})=I_{n}$. 
By assumption, it follows that 
\[
\int_{\partial K} \left(\sum_{i=1}^{d} x(\omega_{i}) \otimes e^{-H_{i}}\right)^{-1} d\lambda^{(n)} (x)
=\Lambda_{w}(e^{H_{1}}, \cdots, e^{H_{d}})=I_{n}. 
\]

\noindent (({\rm ii}) $\Longrightarrow$ ({\rm i})) \ 
Suppose that ({\rm ii}) holds. 
A direct computation shows that 
\begin{equation}\label{conginvofint}
\int_{\partial K} \left(\sum_{i=1}^{d} x(\omega_{i}) \otimes (S^{\ast}A_{i}S)^{-1}\right)^{-1} d\lambda^{(n)} (x)
=
S^{\ast}\left(\int_{\partial K} \left(\sum_{i=1}^{d} x(\omega_{i}) \otimes A_{i}^{-1}\right)^{-1} d\lambda^{(n)} (x)\right)S
\end{equation}
for each $1 \leq n \leq \aleph_{0}$, each $d$-tuple $(A_{1}, \cdots, A_{d}) \in (\mathcal{P}_{n})^{d}$ and every invertible $S \in B(\mathcal{H}_{n})$. 
By definition, the Karcher mean $\Lambda_{w}(A_{1}, \cdots, A_{d})$ satisfies 
\[
\sum_{i=1}^{d} w_{i}\log{(\Lambda_{w}(A_{1}, \cdots, A_{d})^{-1/2}A_{i}\Lambda_{w}(A_{1}, \cdots, A_{d})^{-1/2})}=0. 
\]
Set $H_{i}:=\log{(\Lambda_{w}(A_{1}, \cdots, A_{d})^{-1/2}A_{i}\Lambda_{w}(A_{1}, \cdots, A_{d})^{-1/2})}$ for each $i=1, \cdots, d$. 
Applying ({\rm ii}) to $(H_{1}, \cdots, H_{d})$, we obtain 
\[
\int_{\partial K} \left(\sum_{i=1}^{d} x(\omega_{i}) \otimes e^{-H_{i}}\right)^{-1} d\lambda^{(n)} (x)=I_{n}, 
\]
equivalently, 
\[
\int_{\partial K} \left(\sum_{i=1}^{d} x(\omega_{i}) \otimes (\Lambda_{w}(A_{1}, \cdots, A_{d})^{-1/2}A_{i}\Lambda_{w}(A_{1}, \cdots, A_{d})^{-1/2})^{-1}\right)^{-1} d\lambda^{(n)} (x)=I_{n}. 
\]
By $\eqref{conginvofint}$, it follows that 
\[
\int_{\partial K} \left(\sum_{i=1}^{d} x(\omega_{i}) \otimes A_{i}^{-1}\right)^{-1} d\lambda^{(n)} (x)=\Lambda_{w}(A_{1}, \cdots, A_{d}), 
\]
which completes the proof. 
\end{proof}


Now we fix $d \geq 3$ and restrict our attention to $\coprod_{n \in \mathbb{N}} (\mathcal{P}_{n})^{d}$. 
Moreover, we fix an orthonormal basis of $\mathcal{H}_{n}$ and identify $B(\mathcal{H}_{n})$ with $M_{n}(\mathbb{C})$ and 
$\mathcal{P}_{n}$ with $M_{n}(\mathbb{C})_{++}$. 
We use the same notation for each function in $\mathfrak{M}_{d}$ and its restriction to this set.  

Let $G \in \mathfrak{M}_{d}$ satisfy the following ten properties \cite{And04} for every $n \in \mathbb{N}$: 
  \begin{enumerate}
    \item[(G1)] If $A_{1}, \cdots, A_{d} \in \mathcal{P}_{n}$ commute, then 
    \[
    G(A_{1}, \cdots, A_{d})=(A_{1} \cdot \cdots \cdot A_{d})^{1/d}.
    \] 
    
    \item[(G2)] If $A_{1}, \cdots, A_{d} \in \mathcal{P}_{n}$ and $\alpha_{1}, \cdots, \alpha_{d}>0$, then 
    \[
    G(\alpha_{1}A_{1}, \cdots, \alpha_{d}A_{d})=\left(\prod_{i=1}^{d}\alpha_{i}\right)^{1/d}G(A_{1}, \cdots, A_{d}).
    \] 
    
    \item[(G3)] For all $A_{1}, \cdots, A_{d}\in \mathcal{P}_{n}$ and every permutation $\sigma$ of $\{1, \cdots, d\}$, 
    \[
    G(A_{\sigma{(1)}}, \cdots, A_{\sigma{(d)}})=G(A_{1}, \cdots, A_{d}). 
    \]
    
    \item[(G4)] If $A_{i}, B_{i} \in \mathcal{P}_{n}$ and $A_{i} \leq B_{i}$ for all $i=1, \cdots, d$, then 
    \[
    G(A_{1}, \cdots, A_{d}) \leq G(B_{1}, \cdots, B_{d}). 
    \]
    
    \item[(G5)] If $A_{i}, A_{i}^{(k)} \in \mathcal{P}_{n}$ for all $i=1, \cdots, d$ and 
    $k \in \mathbb{N}$, and $A_{i}^{(k)} \searrow A_{i}$ as $k \to \infty$ for each $i=1, \cdots, d$, then 
    \[
    G(A_{1}^{(k)}, \cdots, A_{d}^{(k)}) \to G(A_{1}, \cdots, A_{d})
    \]
    as $k \to \infty$. 
    
    \item[(G6)] If $A_{1}, \cdots, A_{d} \in \mathcal{P}_{n}$ and $S \in B(\mathcal{H}_{n})$ is invertible, then 
    \[
    G(S^{\ast}A_{1}S, \cdots, S^{\ast}A_{d}S)=S^{\ast}G(A_{1}, \cdots, A_{d})S.
    \]
    
    \item[(G7)] If $A_{1}, \cdots, A_{d}, B_{1}, \cdots, B_{d} \in \mathcal{P}_{n}$, then 
    \[
    G(tA_{1}+(1-t)B_{1}, \cdots, tA_{d}+(1-t)B_{d}) \geq tG(A_{1}, \cdots, A_{d})+(1-t)G(B_{1}, \cdots, B_{d})
    \] 
    for all $0<t<1$. 
    
    \item[(G8)] If $A_{1}, \cdots, A_{d} \in \mathcal{P}_{n}$, then 
    \[
    G(A_{1}, \cdots, A_{d})=G(A_{1}^{-1}, \cdots, A_{d}^{-1})^{-1}.
    \] 
    
    \item[(G9)] If $A_{1}, \cdots, A_{d} \in \mathcal{P}_{n}$, then 
    \[
    {\rm det} \, G(A_{1}, \cdots, A_{d})=\left(\prod_{i=1}^{d}{\rm det} \, A_{i}\right)^{1/d}.
    \] 
    
    \item[(G10)] If $A_{1}, \cdots, A_{d} \in \mathcal{P}_{n}$, then 
    \[
    \left(\frac{1}{d}\sum_{i=1}^{d}A_{i}^{-1}\right)^{-1} \leq G(A_{1}, \cdots, A_{d}) \leq \frac{1}{d}\sum_{i=1}^{d}A_{i}. 
    \]
  \end{enumerate} 

These ten properties are known as the {\it ALM properties}. 
We call an operator mean satisfying them a {\it geometric mean}. 
Both the ALM mean \cite{And04} and the equally weighted Karcher mean \cite{Bha06, Moa05} satisfy the ALM properties \cite{Law11}.  
Let $\mathfrak{G}_{d}$ denote the set of all functions $G \in \mathfrak{M}_{d}$ that satisfy the ALM properties. 

Fix $G \in \mathfrak{G}_{d}$. 
We write $\Lambda$ for the equally weighted Karcher mean. 
By Theorem $\ref{mainthm}$, 
there exists an admissible nc probability measure $\lambda=(\lambda_{m})_{1 \leq m \leq \aleph_{0}}$ on $K$ that represents $G$ and is supported in the nc extreme points $\partial K$. 
We now fix $n \in \mathbb{N}$. 
Then we define a real vector space $V_{n, d}$ by 
\[
V_{n, d}:=\left\{(H_{1}, \cdots, H_{d}) \in (M_{n}(\mathbb{C})_{\rm sa})^{d} : \sum_{i=1}^{d}H_{i}=0\right\} 
\]
and a function $F_{G}$ with respect to $G$ by 
\[
F_{G} : V_{n, d} \to \mathbb{R}, \ 
F_{G}(H_{1}, \cdots, H_{d}):={\rm tr}\left[\int_{\partial K} \left(\sum_{i=1}^{d} x(\omega_{i}) \otimes e^{-H_{i}}\right)^{-1} d\lambda^{(n)} (x)\right]-1, 
\]
where ${\rm tr}$ denotes the normalized trace ${\rm Tr}/n$ on $M_{n}(\mathbb{C})$. 
By Theorem $\ref{mainthm}$, 
\[
G(e^{H_{1}}, \cdots, e^{H_{d}})=\int_{\partial K} \left(\sum_{i=1}^{d} x(\omega_{i}) \otimes e^{-H_{i}}\right)^{-1} d\lambda^{(n)} (x).
\]
Thus, $F_{G}$ is independent of the choice of representing measure $\lambda$. 

Recall that ${\rm det} \, e^{H}=e^{{\rm Tr} \, H}$ for any $H \in M_{n}(\mathbb{C})_{\rm sa}$. 
Then, we have 
\[
{\rm det} \, G(e^{H_{1}}, \cdots, e^{H_{d}})
=\left(\prod_{i=1}^{d}{\rm det} \, e^{H_{i}}\right)^{1/d}
=\exp\left(\frac{1}{d}{\rm Tr} \, \sum_{i=1}^{d}H_{i}\right)
=1
\]
for any $(H_{1}, \cdots, H_{d}) \in V_{n, d}$. 
By the arithmetic--geometric mean inequality, we obtain  
\[
F_{G}(H_{1}, \cdots, H_{d})+1 
=\frac{{\rm Tr} \, G(e^{H_{1}}, \cdots, e^{H_{d}})}{n}
\geq \left({\rm det} \, G(e^{H_{1}}, \cdots, e^{H_{d}})\right)^{1/n}
=1, 
\]
equivalently, 
\begin{equation}\label{trdet}
F_{G}(H_{1}, \cdots, H_{d}) \geq 0
\end{equation}
for any $(H_{1}, \cdots, H_{d}) \in V_{n, d}$. 
Equality holds in $\eqref{trdet}$ if and only if $G(e^{H_{1}}, \cdots, e^{H_{d}})=I_{n}$.  
Therefore, $F_{G}(H_{1}, \cdots, H_{d}) \geq 0$ holds for every $(H_{1}, \cdots, H_{d}) \in V_{n, d}$, and 
$F_{G}(H_{1}, \cdots, H_{d})=0$ if and only if $G(e^{H_{1}}, \cdots, e^{H_{d}})=I_{n}$. 

Fix a $d$-tuple $(A_{1}, \cdots, A_{d}) \in (\mathcal{P}_{n})^{d}$ 
and suppose that $G(e^{H_{1}}, \cdots, e^{H_{d}})=I_{n}$ for every $(H_{1}, \cdots, H_{d}) \in V_{n, d}$. 
Put
\[
S_{i}:=\log(\Lambda(A_{1}, \cdots, A_{d})^{-1/2} A_{i} \Lambda(A_{1}, \cdots, A_{d})^{-1/2})
\]
for each $i=1, \cdots, d$. 
Then, by the Karcher equation $\eqref{karchereq}$, $\sum_{i=1}^{d}S_{i}=0$. 
Thus, $(S_{1}, \cdots, S_{d}) \in V_{n, d}$. 
By (G6) (or (M2)), we obtain 
\begin{align*}
I_{n}
&=G(e^{S_{1}}, \cdots, e^{S_{d}}) \\
&=G(\Lambda(A_{1}, \cdots, A_{d})^{-1/2} A_{1} \Lambda(A_{1}, \cdots, A_{d})^{-1/2}, \cdots, \Lambda(A_{1}, \cdots, A_{d})^{-1/2} A_{d} \Lambda(A_{1}, \cdots, A_{d})^{-1/2}) \\
&=\Lambda(A_{1}, \cdots, A_{d})^{-1/2}G(A_{1}, \cdots, A_{d})\Lambda(A_{1}, \cdots, A_{d})^{-1/2}. 
\end{align*}
Therefore, it follows that $\Lambda(A_{1}, \cdots, A_{d})=G(A_{1}, \cdots, A_{d})$. 

Conversely, it is immediate that $G(e^{H_{1}}, \cdots, e^{H_{d}})=I_{n}$ for every $(H_{1}, \cdots, H_{d}) \in V_{n, d}$ 
if $G=\Lambda$ on $\coprod_{n \in \mathbb{N}} (\mathcal{P}_{n})^{d}$. 

Therefore, we have the following corollary: 

\begin{cor}\label{finalcor}
Let $G \in \mathfrak{G}_{d}$. 
Then, $G=\Lambda$ on $\coprod_{n \in \mathbb{N}} (\mathcal{P}_{n})^{d}$ if and only if $F_{G} \equiv 0$ on $V_{n, d}$ for every $n \in \mathbb{N}$.  
\end{cor}


\section*{Acknowledgements} 
The author is grateful to Professor Yoshimichi Ueda for encouraging the author to read \cite{Dav25} 
and talk on it at our regular seminar on noncommutative Choquet theory, 
and giving many fruitful comments on this paper, which enabled the author to improve this paper. 
What the author learned at the seminar laid much of the groundwork for this paper. 
In particular, a technique learned at the seminar proved useful in the proof of Lemma $\ref{finitelevel}$ 
and it was the final ingredient to complete this paper. 
The insights and comments that he kindly shared during the seminar were very helpful in writing this paper. 

The author also expresses his gratitude to Professor Kenta Kojin. 
The author learned a great deal from him during the seminar.  
In March 2026, he kindly gave an intensive course on noncommutative function theory for graduate students, including the author. 
Much of this paper builds on what the author learned at the course. 
Moreover, he kindly took the time to answer the author's question and and gave the author information about the references, 
which helped simplifying the proof of Lemma $\ref{compression}$.  


\appendix

\section{The Proofs of Lemmas \ref{FujimotoLem33} and \ref{intgCauchy}} 

In this appendix, we give proofs of Lemmas \ref{FujimotoLem33} and \ref{intgCauchy} for the convenience of the readers. 

\begin{lem}[Lemma \ref{FujimotoLem33}]
${\rm BS}(Z, B(\mathcal{H}))$ is dense in ${\rm BM}(Z, B(\mathcal{H}))$ with respect to the weak$^{\ast}$-uniform convergence topology. 
\end{lem}

\begin{proof}
Let $f \in {\rm BM}(Z, B(\mathcal{H}))$ and put $R=\|f\|_{\infty}$. 
Then, we have 
\[
f(Z) \subset [B(\mathcal{H})]_{R}:=\{a \in B(\mathcal{H}) : \|a\|_{B(\mathcal{H})} \leq R\}. 
\] 
As noted in Section 3.3, the weak$^{\ast}$ topology on $[B(\mathcal{H})]_{R}$ is metrizable. Let $\delta$ be a metric inducing this topology. 
By the Banach--Alaoglu theorem, 
$([B(\mathcal{H})]_{R}, \delta)$ is compact and hence totally bounded. 
Then, for every $n \in \mathbb{N}$, there exist finitely many $a_{1}^{(n)}, \cdots, a_{k_{n}}^{(n)} \in [B(\mathcal{H})]_{R}$ such that 
\[
[B(\mathcal{H})]_{R} \subset \bigcup_{i=1}^{k_{n}} U_{i}^{(n)}, 
\]
where $U_{i}^{(n)}:=\{b \in [B(\mathcal{H})]_{R} : \delta(b, a_{i}^{(n)})<1/n\}$ for each $i=1, \cdots, k_{n}$. 
For fixed $n$, 
\[
E_{j}^{(n)}:=f^{-1}(U_{j}^{(n)}) \backslash \bigcup_{i<j} f^{-1}(U_{i}^{(n)}) 
\]
is in ${\rm Bor}(Z)$ since each $U_{l}^{(n)}$ is weak$^{\ast}$ open in $[B(\mathcal{H})]_{R}$ and $f$ is measurable. 
Moreover, $E_{1}^{(n)}, \cdots, E_{k_{n}}^{(n)}$ are pairwise disjoint. 
Define the simple function 
\[
s_{n}:=\sum_{j=1}^{k_{n}} \chi_{E_{j}^{(n)}} a_{j}^{(n)}. 
\]
By construction, 
\[
\sup_{z \in Z} \delta(s_{n}(z), f(z)) \leq \frac{1}{n}. 
\]
Each $\rho \in B(\mathcal{H})_{\ast}$ is uniformly continuous on the compact metric space $([B(\mathcal{H})]_{R}, \delta)$. 
Hence 
\[
\sup_{z \in Z}\left|\rho(s_{n}(z))-\rho(f(z))\right| \to 0 
\]
as $n \to \infty$ for every $\rho \in B(\mathcal{H})_{\ast}$, 
i.e., $s_{n} \to f$ as $n \to \infty$ in the weak$^{\ast}$-uniform convergence topology. 
\end{proof}

Next we will show Lemma \ref{intgCauchy}. 
Fujimoto \cite[Lemma 3.7]{Fuj94} assumes that $\lambda$ is absolutely continuous. 
However, for $M=B(\mathcal{H})$, 
an operator-theoretic approach allows us to dispense with this assumption. 

\begin{lem}[Lemma \ref{intgCauchy}]
Let $\lambda$ be a ${\rm CP}_{\rm nor}(B(\mathcal{H}), N)$-valued Borel measure on $Z$. 
If a sequence $\{s_{n}\}_{n \in \mathbb{N}}$ in ${\rm BS}(Z, B(\mathcal{H}))$ is Cauchy in the weak$^{\ast}$-uniform convergence topology, 
then 
\[
\left\{\int_{Z} s_{n} \, d\lambda \right\}_{n \in \mathbb{N}}
\]
is a Cauchy sequence in the weak$^{\ast}$ topology on $N$. 
\end{lem}

\begin{proof}
By assumption, we have 
\[
\sup_{z \in Z} \left|\rho\left(s_{n}(z)-s_{m}(z)\right)\right| \to 0
\]
as $m, n \to \infty$ for any $\rho \in B(\mathcal{H})_{\ast}$.  
Then the uniform boundedness principle yields $\sup_{n \in \mathbb{N}}\|s_{n}\|_{\infty}<\infty$. 

Fix a positive $\rho \in N_{\ast}$. 
Then 
\[
{\rm BS}(Z, B(\mathcal{H})) \to \mathbb{C}, \ s \mapsto \rho\left(\int_{Z} s \, d\lambda\right)
\]
is a positive linear functional on ${\rm BS}(Z, B(\mathcal{H}))$. 
Pick an arbitrary finite-rank orthogonal projection $P \in B(\mathcal{H})$ and decompose 
\[
s_{n}-s_{m}=P(s_{n}-s_{m})P+(I_{\mathcal{H}}-P)(s_{n}-s_{m})+P(s_{n}-s_{m})(I_{\mathcal{H}}-P). 
\] 
Observe that 
\begin{equation}\label{firstineq}
\left| \rho\left(\int_{Z} P(s_{n}-s_{m})P \, d\lambda\right) \right| \leq \rho\left(\lambda(Z)(I_{\mathcal{H}})\right)\|P(s_{n}-s_{m})P\|_{\infty},
\end{equation}
\begin{equation}\label{secondineq}
\left| \rho\left(\int_{Z} (I_{\mathcal{H}}-P)(s_{n}-s_{m}) \, d\lambda\right) \right|^{2} \leq \rho\left(\lambda(Z)(I_{\mathcal{H}}-P)\right)\rho\left(\lambda(Z)(I_{\mathcal{H}})\right)\|s_{n}-s_{m}\|^{2}_{\infty} 
\end{equation}
and 
\begin{equation}\label{thirdineq}
\left| \rho\left(\int_{Z} P(s_{n}-s_{m})(I_{\mathcal{H}}-P) \, d\lambda\right) \right|^{2} \leq \rho\left(\lambda(Z)(I_{\mathcal{H}})\right)\rho\left(\lambda(Z)(I_{\mathcal{H}}-P)\right)\|s_{n}-s_{m}\|^{2}_{\infty}. 
\end{equation}
Estimates $\eqref{secondineq}$ and $\eqref{thirdineq}$ follow from the Cauchy--Schwarz inequality for the positive linear functional defined above. 
By $\eqref{firstineq}$, $\eqref{secondineq}$ and $\eqref{thirdineq}$, it follows that 
\begin{align*}
\left|\rho\left(\int_{Z} (s_{n}-s_{m}) \, d\lambda\right)\right| 
&\leq 
\rho\left(\lambda(Z)(I_{\mathcal{H}})\right)\|P(s_{n}-s_{m})P\|_{\infty} \\
&\qquad\qquad +2\|s_{n}-s_{m}\|_{\infty}\sqrt{\rho\left(\lambda(Z)(I_{\mathcal{H}})\right)\rho\left(\lambda(Z)(I_{\mathcal{H}}-P)\right)} \\
&\leq 
\rho\left(\lambda(Z)(I_{\mathcal{H}})\right)\|P(s_{n}-s_{m})P\|_{\infty} \\
&\qquad\qquad +2\left(\|s_{n}\|_{\infty}+\|s_{m}\|_{\infty}\right)\sqrt{\rho\left(\lambda(Z)(I_{\mathcal{H}})\right)\rho\left(\lambda(Z)(I_{\mathcal{H}}-P)\right)} 
\end{align*}
for all $m, n \in \mathbb{N}$. 
Choose a sequence of finite-rank orthogonal projections $\{P_{k}\}_{k=1}^{\infty}$ such that 
$P_{k} \nearrow I_{\mathcal{H}}$ in the strong operator topology as $k \to \infty$. 
Let $\{e_{1}, \cdots, e_{r_{k}}\}$ be an orthonormal basis of $P_{k}\mathcal{H}$. 
Then, we have 
\[
\|P_{k}(s_{n}-s_{m})P_{k}\|_{\infty} \leq \sum_{i, j=1}^{r_{k}}\sup_{z \in Z}\left|\left\langle (s_{n}(z)-s_{m}(z))e_{j}, e_{i} \right\rangle_{H}\right| \to 0
\]
as $m, n \to \infty$. 
Thus, 
\begin{align*}
0 
\leq  
\underset{m, n \to \infty}{\rm liminf} \left|\rho\left(\int_{Z} (s_{n}-s_{m}) \, d\lambda\right)\right| 
&\leq 
\underset{m, n \to \infty}{\rm limsup} \left|\rho\left(\int_{Z} (s_{n}-s_{m}) \, d\lambda\right)\right| \\
&\leq 
4 \sup_{n \in \mathbb{N}} \|s_{n}\|_{\infty} \sqrt{\rho\left(\lambda(Z)(I_{\mathcal{H}})\right)\rho\left(\lambda(Z)(I_{\mathcal{H}}-P_{k})\right)}. 
\end{align*}
Letting $P_{k} \nearrow I_{\mathcal{H}}$ yields 
\[
\lim_{m, n \to \infty} \left|\rho\left(\int_{Z} s_{n} \, d\lambda-\int_{Z} s_{m} \, d\lambda\right)\right|=0. 
\]
Since $N_{\ast}$ is linearly spanned by its positive elements, we are done. 
\end{proof}


\vspace{2.5mm}

\noindent {\bf Use of AI tools}. 
No large language models were used in the preparation of this paper. 
We seriously considered whether we should use it to make this work more complete at the final stage. 
Nevertheless, we finally decided to keep the core ideas in secret before making this work public. 

\vspace{2.5mm}


\end{document}